\documentclass[a4paper,fleqn]{cas-sc}

\usepackage[numbers]{natbib}
\usepackage{amsmath,amssymb}
\usepackage{amsthm}
\usepackage{tikz}
\usetikzlibrary{decorations.pathreplacing}
\usepackage{algorithm}
\usepackage{algpseudocode}
\usepackage{placeins}
\usepackage{graphicx}

\numberwithin{equation}{section}
\theoremstyle{plain}
\newtheorem{theorem}{Theorem}[section]
\theoremstyle{definition}
\newtheorem{remark}{Remark}[section]

\begin{document}
\let\WriteBookmarks\relax

\shorttitle{A locally fitted linearized implicit scheme driven by nonlinear steps}
\shortauthors{M. Benzakour Amine}

\title[mode=title]{A locally fitted linearized implicit scheme driven by
nonlinear steps: application to chemotaxis models}

\author[1]{M. {Benzakour Amine}}
\ead{benzakouramine.m@ucd.ac.ma}

\address[1]{D\'epartement de Math\'ematiques, Facult\'e des Sciences
d'El Jadida, Universit\'e Chouaib Doukkali, 24000 El Jadida, Morocco}

\begin{abstract}
This paper presents a new concept for building highly accurate and efficient
linearized implicit schemes: the locally fitted linearization (LFL). Fully
implicit schemes for systems of nonlinear evolution equations are robust and
accurate, but every time step requires solving a large coupled nonlinear
system. Linearized implicit schemes require only a single linear solve per
equation, at the price of evaluating the nonlinear terms at a predicted
state, so that their accuracy is limited by the quality of the prediction.
In the LFL considered here, which is driven by nonlinear steps, each control
volume receives its own prediction rule, fitted on the latest levels of the
solution, refreshed by a few steps of the fully implicit scheme when the
prediction degrades, and validated on its local history. The resulting implicit
scheme (P-LFLI), which is only partially linearized, is combined with a finite volume discretization in space and
the second-order backward differentiation formula (BDF2) in time, and applied
to several
Keller--Segel type chemotaxis models exhibiting pattern formation. In most of the tests, it reaches an accuracy close to that of the
fully implicit scheme, at a cost of the same order as that of the linearized
schemes. A spot-superposition criterion is also introduced to compare the
schemes quantitatively on highly sensitive spiky patterns.
\end{abstract}


\maketitle

\section{Introduction}
\label{sec:intro}

Chemotaxis refers to the oriented movement of cells or organisms in response
to a chemical signal. It is encountered in several biological and medical
applications, such as bacteria aggregation, embryogenesis and tumor growth.
In most of these situations, the cells both produce the chemical signal and
respond to it. This mechanism is known to generate a variety of spatial
patterns including the concentric rings and the regularly spaced spots formed
by bacterial colonies in semi-solid media \cite{budrene1991,budrene1995}, and
the stripe patterns on the integument of embryonic alligators
\cite{murray1990}.

The mathematical description of this mechanism requires a conservation law
for the cell density, whose flux combines diffusion with a drift directed
along the gradient of the chemical, together with a balance equation for the
chemoattractant that the cells produce. Such a system was introduced by
Keller and Segel in 1970 \cite{keller1970} to describe the aggregation of
slime molds. In its generalized form, it reads
\begin{equation}
\left\{
\begin{aligned}
\partial_t u &= \nabla\cdot\bigl(D_u\nabla u - u\,\chi(u,c)\,\nabla c\bigr)
                + f(u),\\
\partial_t c &= D_c\,\Delta c + g(u,c),
\end{aligned}
\right.
\label{eq:ks}
\end{equation}
where $u(x,t)$ denotes the cell density at spatial position $x$ and time $t$,
$c(x,t)$ is the chemoattractant concentration, $D_u$ and $D_c$ are
the diffusion coefficients of the cells and of the chemical, respectively, $\chi(u,c)$ is
the chemotactic sensitivity, $f(u)$ is a function describing cell growth and
death, and $g(u,c)$ is a kinetic function that describes production and
degradation of the chemical signal. The spatial pattern generated by the
system is essentially decided by $\chi$, $f$ and $g$, so that \eqref{eq:ks}
is better regarded as a family of models than as a single one. For a survey
of its variants, the reader is referred to \cite{painter2019,hillen2009}.

When $\chi(u,c)$ is a positive constant, $f(u)=0$ and $g(u,c)=u-c$, the
system \eqref{eq:ks} reduces to the so-called minimal model. It is well known
that in two or more space dimensions the solution of this model may blow up
in finite time \cite{horstmann2003,hillen2009,perthame2007}. Several works
are still devoted to the numerical capture of this blow-up (see, e.g.,
\cite{mostajeran2023,shi2023,chen2026,jungel2019}).

The first model considered in this work is obtained from \eqref{eq:ks} by
assuming that the chemoattractant diffuses much faster than the cells, so
that the equation for the chemoattractant becomes elliptic. It reads
\begin{equation}
\left\{
\begin{aligned}
\partial_t u &= D_u\Delta u - \chi\,\nabla\cdot(u\nabla c)
  &&\text{in }\Omega_T,\\
0 &= \Delta c + \frac{u}{u+1} - c &&\text{in }\Omega_T,
\end{aligned}
\right.
\label{eq:pe}
\end{equation}
with zero-flux boundary and initial conditions
\begin{equation}
\nabla u\cdot\nu = \nabla c\cdot\nu = 0 \ \text{ on }
\partial\Omega\times(0,T),\qquad u(\cdot,0)=u_0 \ \text{ in }\Omega.
\label{eq:bc}
\end{equation}
Here and throughout the paper, $D_u$ and $\chi$ are positive constants,
$\Omega\subset\mathbb{R}^2$ is an open bounded set,
$\Omega_T:=\Omega\times(0,T)$, $\nu$ is the outward unit normal on
$\partial\Omega$, and $u_0$ is a nonnegative function. The
parabolic--parabolic version of \eqref{eq:pe} was introduced by Oster and
Murray in the framework of developmental biology \cite{oster1989}. In
\cite{murray1990}, the stripe patterns observed on the dorsal integument of
embryonic alligators have been attributed to such a mechanism. Concerning the
numerical approximation of \eqref{eq:pe}--\eqref{eq:bc}, a decoupled finite
volume scheme with an additional correction term has been developed in
\cite{akhmouch2017cam}. Linearized implicit schemes based on a single-layer
neural network have also been applied to this system in \cite{benzakour2020}.

The second model considered in this paper is the following Keller--Segel
system with a growth term:
\begin{equation}
\left\{
\begin{aligned}
\partial_t u &= D_u\Delta u - \chi\,\nabla\cdot(u\nabla c) + f(u)
  &&\text{in }\Omega_T,\\
\partial_t c &= \Delta c - \lambda c + u &&\text{in }\Omega_T,
\end{aligned}
\right.
\label{eq:growth}
\end{equation}
subject to zero-flux boundary conditions and suitable initial conditions,
where $\lambda$ is a positive constant and $f$ is a polynomial growth term.
The combination of chemotaxis with growth gives the system a much richer
dynamics, and a variety of bacterial patterns can be produced by changing $f$
and the chemotactic sensitivity \cite{aida2006}; a suitable choice of $f$
also rules out the blow-up of the minimal model \cite{winkler2010}.
Concerning numerical methods, flux-corrected finite element methods have been
applied to this system in \cite{strehl2010,strehl2013}. Semi-implicit finite
volume schemes have been proposed and analyzed in \cite{akhmouch2016}. A time
semi-exponentially fitted scheme has been derived for this system in
\cite{akhmouch2017calcolo}. A Petrov--Galerkin finite element method has been
used in \cite{zhao2020} to simulate the model on stationary surfaces.

The last two models describe the formation of patterns by chemotactic
bacteria in the presence of a nutrient, and they differ from the previous
ones by a saturating chemotactic sensitivity. The first one is set in a
semi-solid medium and involves three unknowns, the bacterial density $u$, the
chemoattractant concentration $v$ and the nutrient concentration $w$:
\begin{equation}
\left\{
\begin{aligned}
&\partial_t u
  + \alpha\,\nabla\cdot\Bigl(\frac{u}{(1+v)^2}\nabla v\Bigr)
  = d_u\Delta u
     + \rho\,u\Bigl(\frac{\delta w^2}{1+w^2}-u\Bigr),\\
&\partial_t v = d_v\Delta v
     + \mu\,\frac{w\,u^2}{\sigma+u^2} - \gamma\,u v,\\
&\partial_t w = d_w\Delta w - \kappa\,\frac{u\,w^2}{1+w^2},
\end{aligned}
\right.
\label{eq:solid}
\end{equation}
with zero-flux boundary conditions, all the coefficients being positive
constants. This system was proposed by Tyson, Lubkin and Murray
\cite{tyson1999prsb} as a minimal mechanism able to reproduce the swarm rings
and the spot patterns reported by Budrene and Berg
\cite{budrene1991,budrene1995}. Concerning numerical methods, fractional step
methods have been applied to \eqref{eq:solid} in \cite{tyson2000}. A
second-order positivity preserving central-upwind scheme has been proposed in
\cite{chertock2008} and a coupled lattice Boltzmann method has been developed
in \cite{yang2014}.

When the medium is liquid, the nutrient is abundant and uniformly
distributed, so that $w$ may be regarded as a constant; dropping in addition
the growth and the consumption of cells, the model reduces to
\begin{equation}
\left\{
\begin{aligned}
&\partial_t u
  + \alpha\,\nabla\cdot\Bigl(\frac{u}{(1+v)^2}\nabla v\Bigr)
  = d_u\Delta u,\\
&\partial_t v = d_v\Delta v + \mu\,\frac{w\,u^2}{\sigma+u^2},
\end{aligned}
\right.
\label{eq:liquid}
\end{equation}
with zero-flux boundary conditions. Although the equation for $u$ in
\eqref{eq:liquid} has no source, so that the mass of cells is conserved
exactly, the system still produces
aggregation patterns from a randomly perturbed uniform state
\cite{tyson1999jmb}. Concerning numerical methods, an explicit scheme with an
optimal adaptive time step has been used in \cite{chiu2007}. The
central-upwind scheme and the lattice Boltzmann method mentioned previously
have also been applied to this system \cite{chertock2008,yang2014}.
Three-dimensional simulations have been performed in \cite{strehl2013} by a
positivity-preserving finite element method. A characteristic finite element
method has also been proposed in \cite{xiao2019} to simulate the model on
surfaces.

The systems presented above are strongly coupled and nonlinear, the
chemotactic term being the main source of difficulty. The choice of the time
discretization is therefore a central issue in their numerical approximation.
Three strategies are commonly adopted, in combination with the space
discretizations most used for such systems, namely finite difference, finite
volume, finite element and discontinuous Galerkin methods. In the explicit
approach, no algebraic system has to be solved, but the time step is subject
to a CFL condition. Such a condition has been discussed in \cite{tyson2000},
and an adaptive time step based on a stability analysis of the spectrum has
been designed in \cite{chiu2007}. The fully implicit approach is free of any
CFL condition and remains reliable when the chemotactic sensitivity is large.
However, a coupled nonlinear system involving all the unknowns must be solved
at each time step, usually by a Newton-type method, which makes each step
expensive. Strategies have been proposed in order to reduce this cost, such
as the two-grid finite element method proposed in \cite{hu2026}. In the third
approach, the nonlinear terms are linearized by means of the previously
computed values, so that only linear systems of the size of a single unknown
have to be solved at each time step. For the Keller--Segel equations, decoupled second-order schemes based on
BDF formulas have been proposed in \cite{wang2022}, and a decoupled linear
scheme combining a Crank--Nicolson discretization with a linear
extrapolation in \cite{xu2025}.
The convergence of such decoupled
linearized schemes has been established without imposing any condition
relating the time step to the mesh size
\cite{akhmouch2017cam,akhmouch2017calcolo,chamoun2014,andreianov2011,zhou2017,herda2025}.
Their accuracy, however, depends entirely on the quality of the
linearization. In the comparison carried out in \cite{strehl2012}, it has
remained lower than the accuracy of the fully implicit approach for every
time step and every chemotactic sensitivity considered, the difference
becoming more pronounced for larger time steps and stronger chemotactic
sensitivities. The lack of accuracy of decoupled schemes with respect to
fully implicit ones is a well-known issue for systems of nonlinear partial
differential equations in general, and iterative approaches have been
developed in order to overcome it (see, e.g.,
\cite{kim2011,moncorge2018,mikelic2013}).

In the present work, a new concept for the construction of decoupled
linearized schemes is proposed. It will be referred to as locally fitted
linearization (LFL). In this approach, each cell of the spatial mesh is given
its own predictor, in place of a linearization formula common to the whole
domain. LFL gives rise to a family of locally fitted linearized
implicit (LFLI) methods. In this paper, a limited number of nonlinear steps
is performed to refresh the predictor. It could be said
that the linearized scheme learns from these nonlinear steps, but the word
fitting is preferred here, since learning now refers specifically to machine
learning techniques. The nonlinear steps are not performed at prescribed
times; they are called by an algorithm which is a developed version of the
selected steps training algorithm introduced by Benzakour in
\cite{benzakour2020}. The method proposed here is only partially linearized,
since a limited number of nonlinear steps is performed, and it will be
denoted by P-LFLI. The objective is to construct a scheme which has the
following properties:
\begin{itemize}
\item It should recover the accuracy of the fully implicit scheme, or
      approach it closely.
\item Its computational time should remain close to the computational time of
      a linearized implicit scheme.
\item Its stability should be comparable to the stability of the fully
      implicit scheme.
\item It should apply to any coupled nonlinear system of partial
      differential equations that admits a linearized implicit scheme.
\end{itemize}

This paper is organized as follows. In Section~\ref{sec:schemes}, the fully
implicit scheme and two decoupled linearized schemes, finite volume in space
and second-order backward differentiation formula in time, are presented for
the problem \eqref{eq:pe}--\eqref{eq:bc}. Section~\ref{sec:lfl} introduces
the P-LFLI method. Its different components are analyzed thoroughly in this
section, and the resulting algorithm is given. The existence of the
numerical solution is also established, and the relation with the SSTLI
method is discussed. In Section~\ref{sec:num}, numerical tests are performed
on chemotaxis models exhibiting pattern formation, in order to
compare the accuracy and the computational time of P-LFLI with those of the
fully implicit and the linearized schemes. Finally,
Section~\ref{sec:conclusion} presents a conclusion.

\section{The fully implicit and the decoupled linearized schemes}
\label{sec:schemes}

\subsection{Definitions and notations}

The space discretization is built on an admissible finite volume mesh
$\mathcal{T}$ of $\Omega$, in the sense of Definition 9.1 of
\cite{eymard2000}. Such a mesh consists of control volumes, of edges and
of points. The control volumes are open convex polygons, and the set they
form is denoted by the same symbol as the mesh itself. The edges are
collected in a set $\mathcal{E}$, those of a control volume $K$ in
$\mathcal{E}_K$, and those of $\mathcal{E}_K$ which are not contained in
$\partial\Omega$ in $\mathcal{E}^{\mathrm{int}}_K$. Each control volume $K$ carries a point $x_K\in K$, and
these points obey an orthogonality condition: the straight line joining $x_K$
to $x_L$ is orthogonal to the edge $\sigma=K|L$ whenever $K$ and $L$ are
neighbours. The set of the neighbours of $K$ is
denoted by $\mathcal{N}(K)$.

The Lebesgue measure in $\mathbb{R}^2$ and in $\mathbb{R}$ is denoted by $m$,
and the Euclidean distance by $d$. For $\sigma\in\mathcal{E}_K$ we set
\begin{equation}
d_\sigma =
\begin{cases}
d(x_K,\sigma) & \text{if } \sigma\subset\partial\Omega,\\[2pt]
d(x_K,x_L) & \text{if } \sigma=K|L,
\end{cases}
\qquad
\tau_\sigma = \frac{m(\sigma)}{d_\sigma}.
\label{eq:tau}
\end{equation}

Let $X(\mathcal{T})$ be the set of the functions from $\Omega$ to
$\mathbb{R}$ which are constant over each control volume of the mesh. For
$v\in X(\mathcal{T})$, the value taken on $K$ is written $v_K$, and the
discrete $L^p$ norm, $1\le p<\infty$, reads
\begin{equation}
\|v\|_p = \Bigl(\sum_{K\in\mathcal{T}} m(K)\,|v_K|^p\Bigr)^{1/p}.
\label{eq:lp}
\end{equation}
The oriented difference across an edge of $\mathcal{E}_K$ is denoted by
\begin{equation}
\mathrm{D}v_{K,\sigma} =
\begin{cases}
v_L - v_K & \text{if } \sigma = K|L,\\
0 & \text{if } \sigma\subset\partial\Omega.
\end{cases}
\label{eq:dks}
\end{equation}

The interval $(0,T)$ is divided into $N$ steps of equal length
$\Delta t = T/N$, and we set $t_n = n\Delta t$. The maximal diameter of the
control volumes is denoted by $h$.

\subsection{The fully implicit scheme}

The fully implicit scheme is obtained by taking both unknowns of
\eqref{eq:pe} at time $t_{n+1}$: find $(u^{n+1},c^{n+1})$ such that, for all
$K\in\mathcal{T}$ and $n=0,\dots,N-1$,
\begin{align}
&m(K)\,\frac{3u^{n+1}_K - 4u^n_K + u^{n-1}_K}{2\Delta t}
 + \sum_{\sigma\in\mathcal{E}_K} F^{n+1}_{K,\sigma} = 0,
\label{eq:fiu}\\[4pt]
&-\sum_{\sigma\in\mathcal{E}_K}\tau_\sigma\,\mathrm{D}c^{n+1}_{K,\sigma}
 + m(K)\,c^{n+1}_K
 = m(K)\,\frac{u^{n+1}_K}{u^{n+1}_K+1},
\label{eq:fic}
\end{align}
completed by the discrete initial condition
\begin{equation}
u^0_K = \frac{1}{m(K)}\int_K u_0(x)\,dx,
\qquad K\in\mathcal{T}.
\label{eq:u0}
\end{equation}
Here $u^n_K$ and $c^n_K$ denote the approximations of the mean values of $u$
and $c$ on the control volume $K$ at time $t_n$, and $u^n$ and $c^n$ the
corresponding elements of $X(\mathcal{T})$, which will be called the levels
of the discrete solution. The time derivative in \eqref{eq:fiu} is discretized by the second-order
backward differentiation formula, which is used by every scheme below. Since
$u^{-1}$ is not available, the first step is performed with the backward
Euler quotient $(u^1_K-u^0_K)/\Delta t$.

The term $F^{n+1}_{K,\sigma}$ is the numerical convection--diffusion flux
through the edge $\sigma$, for which the exponentially fitted approximation
of Il'in \cite{ilin1969}, known as the Scharfetter--Gummel scheme in
semiconductor device modelling \cite{scharfetter1969}, is adopted, as in
\cite{akhmouch2017calcolo}. For
all $K\in\mathcal{T}$ and $\sigma\in\mathcal{E}_K$ it reads
\begin{equation}
F^{n+1}_{K,\sigma} =
\begin{cases}
0 & \text{if } \sigma\subset\partial\Omega,\\[4pt]
\tau_\sigma D_u
\Bigl(
B\bigl(-\mathrm{Pe}^{n+1}_{K,\sigma}\bigr)\,u^{n+1}_K
- B\bigl(\mathrm{Pe}^{n+1}_{K,\sigma}\bigr)\,u^{n+1}_L
\Bigr)
& \text{if } \sigma = K|L,
\end{cases}
\qquad
\mathrm{Pe}^{n+1}_{K,\sigma} = \frac{\chi}{D_u}\,\mathrm{D}c^{n+1}_{K,\sigma},
\label{eq:ilin}
\end{equation}
where $B$ is the Bernoulli function,
\begin{equation}
B(0)=1,
\qquad
B(x) = \frac{x}{e^x-1},\quad x\in\mathbb{R}\setminus\{0\}.
\label{eq:bern}
\end{equation}
This flux is the exact flux of a one-dimensional convection--diffusion
operator with constant coefficients, posed between the two centres $x_K$ and
$x_L$. It is unconditionally stable for convection--diffusion equations, and,
depending on the size of $\mathrm{Pe}^{n+1}_{K,\sigma}$, which is the local P\'eclet
number of the edge, it may be second order accurate, whereas the upwind flux
is always of first order \cite{lazarov1996}.

The two discrete equations are coupled, and neither of them can be solved
alone. The source of \eqref{eq:fic} is a nonlinear function of $u^{n+1}$, and
the coefficients of the flux \eqref{eq:ilin} in \eqref{eq:fiu} depend on
$c^{n+1}$, so that \eqref{eq:fiu}--\eqref{eq:fic} is a nonlinear system whose
unknown is the pair $(u^{n+1},c^{n+1})$ and whose size is twice the number of
control volumes. It will be solved at each time step by Newton's method.
This scheme, which will be referred to as \textbf{FI}, is the most accurate of those
considered here and it is also by far the most expensive, for the reasons
recalled in Section \ref{sec:intro}: a nonlinear system of twice the size has
to be assembled and solved several times per time step. In the sequel, a step
of FI will be called a \emph{nonlinear step}.

\subsection{Two decoupled linearized schemes}

The two schemes of this section break the coupling of
\eqref{eq:fiu}--\eqref{eq:fic} in the same way: the source of the elliptic
equation is evaluated, not from $u^{n+1}$, but from a quantity which is
already available when the step begins. Let
$\tilde u^{n+1}\in X(\mathcal{T})$ denote such a quantity, which will be
called the \emph{predictor}, and consider the following step, which will be
called a \emph{linearized step}: find $(c^{n+1},u^{n+1})$ such that, for all
$K\in\mathcal{T}$ and $n=0,\dots,N-1$,
\begin{align}
&-\sum_{\sigma\in\mathcal{E}_K}\tau_\sigma\,\mathrm{D}c^{n+1}_{K,\sigma}
 + m(K)\,c^{n+1}_K
 = m(K)\,\frac{\tilde u^{n+1}_K}{\tilde u^{n+1}_K+1},
\label{eq:cstep}\\[4pt]
&m(K)\,\frac{3u^{n+1}_K - 4u^n_K + u^{n-1}_K}{2\Delta t}
 + \sum_{\sigma\in\mathcal{E}_K} F^{n+1}_{K,\sigma} = 0,
\label{eq:ustep}
\end{align}
together with the same initial condition \eqref{eq:u0}.
The two equations are solved one after the other. Equation \eqref{eq:cstep}
is linear in $c^{n+1}$; once $c^{n+1}$
is known, the coefficients of the flux \eqref{eq:ilin} are determined and
\eqref{eq:ustep} is linear in $u^{n+1}$. A linearized step thus costs two linear
systems of size $\mathrm{card}(\mathcal{T})$, and the whole
nonlinearity of the time step is carried by the predictor alone.

The first scheme is obtained with the simplest predictor, namely the level
of the solution which has just been computed,
\begin{equation}
\tilde u^{n+1}_K = u^n_K .
\label{eq:si}
\end{equation}
The scheme \eqref{eq:cstep}--\eqref{eq:si} is the semi-implicit scheme. It
will be referred to as \textbf{SI}.

The second scheme replaces this prediction, which ignores the motion of the
solution, by the linear extrapolation of its last two levels,
\begin{equation}
\tilde u^{n+1}_K = 2u^n_K - u^{n-1}_K.
\label{eq:lin}
\end{equation}
The scheme
\eqref{eq:cstep}--\eqref{eq:ustep}, \eqref{eq:lin} will be referred to as
\textbf{EXT}. It requires $u^n$ and $u^{n-1}$, and its first step is therefore performed with
\eqref{eq:si}.

The two schemes have exactly the same cost per time step, two linear systems
of the size of a single unknown. They differ only in the predictor, and this is where the
next section starts.

\section{The P-LFLI method}
\label{sec:lfl}

\subsection{The concept}

The two linearized schemes of Section \ref{sec:schemes} differ only in the
predictor,
and in both cases the predictor is given by a formula which is the same in
every control volume. Writing \eqref{eq:si} and \eqref{eq:lin} as
\begin{equation}
\tilde u^{n+1}_K = a_K\,u^{n-1}_K + b_K\,u^n_K,
\label{eq:pred}
\end{equation}
the semi-implicit scheme is the choice $(a_K,b_K)=(0,1)$ and the extrapolated
scheme is the choice $(a_K,b_K)=(-1,2)$, both being imposed uniformly over
the mesh. Nothing, however, forces the pair to be the same everywhere. The
solution of a chemotaxis problem is smooth and almost stationary on most of
the domain and moves quickly on a small part of it, so that a prediction
which is excellent in one control volume may be poor in its neighbour, and a
formula chosen once for the whole domain can only be a compromise between
these two situations.

The concept proposed in this paper consists in removing this compromise. The
pair $(a_K,b_K)$ of \eqref{eq:pred} is attached to the control volume, and it
is not chosen a priori but computed from the levels of the solution which
have already been obtained in that control volume. The linearization is then no longer a
formula applied to the equation, but a quantity fitted on the discrete
solution, cell by cell; it will be called a \emph{locally fitted
linearization} (LFL), and a scheme which linearizes in this way will be
called a locally fitted linearized implicit (LFLI) scheme. A linearized step of
an LFLI scheme is the step \eqref{eq:cstep}--\eqref{eq:ustep}, so that the
cost per step of SI and of EXT is kept; what changes is the quality of the
prediction which enters it.

Two questions have to be answered before this idea produces a scheme. On
which levels of the solution is the pair fitted, and what guarantees that a
fitted pair is
better than $(-1,2)$? The answer given here to the first question is what
keeps the method from being entirely linearized. The pair is fitted on the
levels which the computation has just produced, and whenever the prediction
fails, these
levels are refreshed by nonlinear steps, that is, by steps of the fully
implicit scheme \eqref{eq:fiu}--\eqref{eq:fic}. Such steps are performed
only then. The method is therefore only partially linearized, and
it is denoted by P-LFLI.

\subsection{The local fit and its validation}
\label{sec:fit}

\paragraph{The window and the fit.}
The pair $(a_K,b_K)$ is meant to reproduce the way the discrete solution
propagates from one step to the next, so the fit and its validation
rest on the five most recent levels of that solution. Four of them are kept in memory and
denoted, in the control volume $K$, by $w_{0,K},\dots,w_{3,K}$; these four
levels will be called the window. The fifth, denoted by $w_{4,K}$, is the one
which has just been computed. The window gives two equations per
control volume,
\begin{equation}
a_K\,w_{0,K} + b_K\,w_{1,K} = w_{2,K},
\qquad
a_K\,w_{1,K} + b_K\,w_{2,K} = w_{3,K},
\label{eq:fit2x2}
\end{equation}
which form a $2\times 2$ linear system whose determinant and solution are
\begin{equation}
\Delta_K = w_{0,K}w_{2,K} - w_{1,K}^2,
\qquad
a_K = \frac{w_{2,K}^2 - w_{1,K}w_{3,K}}{\Delta_K},
\qquad
b_K = \frac{w_{0,K}w_{3,K} - w_{1,K}w_{2,K}}{\Delta_K}.
\label{eq:cramer}
\end{equation}
The system \eqref{eq:fit2x2} is solved exactly and independently in each
control volume, at the cost of a few arithmetic operations per cell. When the
determinant $\Delta_K$ vanishes, the pair is rejected.

\begin{figure}[pos=!ht]
\centering
\begin{tikzpicture}[x=1bp,y=1bp]
\node[anchor=south west,inner sep=0pt] at (0,0)
  {\includegraphics{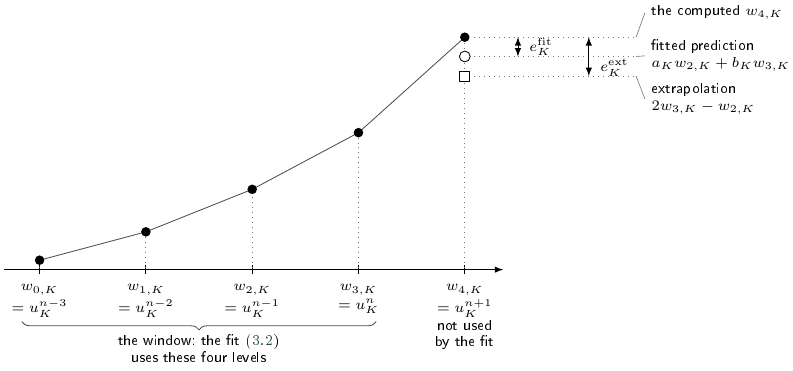}};
\fill[white] (117.4,9.4) rectangle (134.9,17.6);
\node[anchor=base west,inner sep=0pt,font=\scriptsize] at (117.93,11.77)
  {\eqref{eq:fit2x2}};
\end{tikzpicture}
\caption{The out-of-sample validation in one control volume $K$. The pair
$(a_K,b_K)$ is computed from the window alone, and is then asked to predict
$w_{4,K}$, which it has not seen; the linear extrapolation is asked
the same question. The
control volume keeps the fitted pair when
$e^{\mathrm{fit}}_K<e^{\mathrm{ext}}_K$, as here, and falls back on
$(a_K,b_K)=(-1,2)$ otherwise. This figure was generated by Claude Opus 5.5 (Anthropic) from an idea of the author.}
\label{fig:duel}
\end{figure}

\paragraph{Validation and competition.}
The fit has used the window and nothing else, so $w_{4,K}$ does not appear
in \eqref{eq:fit2x2}. It is on $w_{4,K}$ that the validation takes place:
the fitted pair is put in direct competition with the linear extrapolation.
Setting
\begin{equation}
e^{\mathrm{fit}}_K = \bigl|a_K w_{2,K} + b_K w_{3,K} - w_{4,K}\bigr|,
\qquad
e^{\mathrm{ext}}_K = \bigl|2w_{3,K} - w_{2,K} - w_{4,K}\bigr|,
\label{eq:duel}
\end{equation}
the control volume keeps the pair \eqref{eq:cramer} if the determinant does
not vanish and if
\begin{equation}
e^{\mathrm{fit}}_K < e^{\mathrm{ext}}_K,
\label{eq:duelcrit}
\end{equation}
and it falls back on $(a_K,b_K)=(-1,2)$ otherwise. This validation answers
the second question. The criterion \eqref{eq:duelcrit} involves no threshold and no
parameter: it is a comparison between the two pairs on $w_{4,K}$, which
neither of them has seen, and the control volume keeps the fitted pair only
if that pair has just been shown to predict better than the formula it would
replace. Here $w_{4,K}$ plays two roles in succession: it decides which
pair the control volume keeps, and it then becomes one of the two levels on
which that pair acts in \eqref{eq:pred}. It never enters the computation of
$a_K$ and $b_K$, which is what makes \eqref{eq:duelcrit} a validation and not
a fit. A control volume in which the local dynamics is not reproduced by
\eqref{eq:pred}, because a front is crossing it or because the window is
polluted by round-off, returns of itself to the extrapolated scheme. In
this sense, the fitted predictor is not used where it has just been beaten,
and EXT is the competitor of the fitted pair in the validation test.
Figure~\ref{fig:duel} shows the validation on a single control volume, with
the two predictions and the two errors.

One last precaution completes the definition. The quantity which enters the
linearized step is not \eqref{eq:pred} itself but its positive part,
$\max(\tilde u^{n+1}_K,0)$. Unlike the two fixed formulas of Section
\ref{sec:schemes}, the pair \eqref{eq:cramer} is not constrained in any way,
whereas a negative cell density has no physical meaning; the prediction is
therefore made admissible before being used. The truncation is part of the
definition of the LFL predictor, and the truncated value is also the one
which the acceptance test below compares with $u^{n+1}$. For a system whose
unknowns are not required to remain nonnegative, it can simply be omitted.

\subsection{The nonlinear steps}
\label{sec:nonlin}

The validation of the fitted pair is a relative test: it says that the pair
predicts better than the extrapolation, and nothing more. Both may be poor at
the same time, as happens when the solution changes regime. The scheme must
therefore measure the quality of its own prediction, and repair it when that
quality proves insufficient. The measure compares the
predictor of P-LFLI with the simplest predictor there is, the one of the
semi-implicit scheme. Once a linearized step has produced $u^{n+1}$, the
error made by the predictor which has produced it is known,
and so is the error which the predictor of SI would have made on $u^{n+1}$,
since that predictor is $u^n$. We therefore set
\begin{equation}
E_{\mathrm{P}} = \|u^{n+1} - \tilde u^{n+1}\|_2,
\qquad
E_{\mathrm{SI}} = \|u^{n+1} - u^{n}\|_2,
\qquad
S = \frac{E_{\mathrm{P}}}{E_{\mathrm{SI}}},
\qquad
R = \frac{1}{S},
\label{eq:ratio}
\end{equation}
so that $E_{\mathrm{P}}$ is the error of the prediction, $E_{\mathrm{SI}}$ the
error the predictor of SI would have made on $u^{n+1}$, and $S$ the
ratio of the two. The quantities $E_{\mathrm{P}}$, $E_{\mathrm{SI}}$, $S$ and $R$ are computed anew at each linearized step, whereas $\beta$ is carried from one step to the next; the step index is therefore omitted, and the test below uses the value of $\beta$ reached before the step, which is updated only afterwards. Only this ratio
is used below, so that any norm proportional to the Euclidean norm of the
vector of the unknowns leads to the same quantity. A small $S$ means that
$E_{\mathrm{P}}$ is far below $E_{\mathrm{SI}}$, and a value of $S$ close to
one means that the fitted predictor has done no better than freezing the
solution at its previous level.
The computed $u^{n+1}$ is then processed by the following acceptance test, which
depends on a single quantity $\beta\ge 2$:
\begin{itemize}
\item \textbf{Acceptance}: $S\le 1/\beta$, $u^{n+1}$ is accepted, the pairs
      $(a_K,b_K)$ are fitted again and validated on it, and it then enters
      the window.
\item \textbf{Acceptance with refreshment}: $1/\beta < S \le 1/2$,
      $u^{n+1}$ is accepted and the next four steps are nonlinear
      steps.
\item \textbf{Rejection}: $S > 1/2$, $u^{n+1}$ is discarded and the
      next four steps are nonlinear steps, the first of them recomputing
      the discarded step.
\end{itemize}
This is the purpose of the test. Whatever the outcome, no level produced by a
linearized step and kept in the computation has been predicted with an error
larger than half the increment of the step: $E_{\mathrm{P}}\le
E_{\mathrm{SI}}/2$ at every kept linearized step, and $E_{\mathrm{P}}\le
E_{\mathrm{SI}}/\beta$ at every acceptance. The prediction is thus never
allowed to come close to the quality of the predictor of SI, and the margin is
not fixed in advance: the update of $\beta$ of Section \ref{sec:ratchet}
makes it follow the performance the predictor has already shown.

The quantity $\beta$ is the threshold of acceptance: the larger it is, the
more accurate the prediction must be to be accepted. The way it is computed,
and the way it is updated in each of the three outcomes, is the object of
Section \ref{sec:ratchet}. As long as the steps are accepted, no nonlinear
step is performed and the window fills with levels produced by the linearized
steps. The predictor is then fitted on data to which it has itself
contributed. The nonlinear steps restore the fully implicit operator in the
window when acceptance is no longer obtained.

The number of nonlinear steps is not arbitrary: it is what the window
requires. In both outcomes which call them, the level which precedes the
nonlinear phase provides $w_0$ and the four
nonlinear steps provide $w_1,\dots,w_4$, so that every level the fit and its
validation use, except the oldest, comes from the fully implicit operator. The fit is
performed once, at the end of the nonlinear phase. The method cannot start by
itself either: five nonlinear steps are performed at the beginning of the
computation. One of them is spent on the
first step, which is a backward Euler step with a different effective step
size, and whose level can therefore only fill the place of $w_0$.

\begin{figure}[pos=!ht]
\centering
\includegraphics{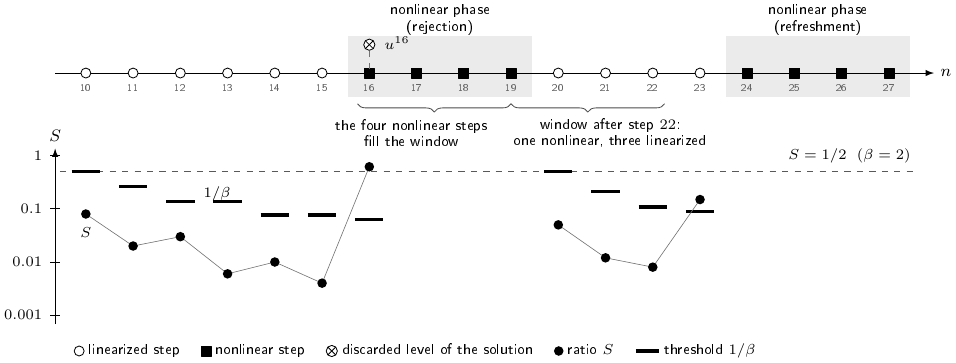}
\caption{A portion of a computation, after the initialization. Below, on a
logarithmic
scale, the ratio $S$ of \eqref{eq:ratio}, the fixed threshold $1/2$ and the
moving threshold $1/\beta$ applied at each linearized step, whose floor $\beta=2$ is the line $S=1/2$ itself.
A ratio below $1/\beta$ is an acceptance, which may raise $\beta$; between
$1/\beta$ and $1/2$, an acceptance with refreshment, as at step $23$; above
$1/2$, a rejection, as at step $16$, whose level of the solution is discarded
and recomputed.
Each nonlinear phase ends with $\beta$ reset to the floor. The first brace shows that the
nonlinear phase fills the window, the second the window after step $22$. The values are illustrative. This figure was generated by Claude Opus 5.5 (Anthropic) from an idea of the author.}
\label{fig:run}
\end{figure}

\subsection{The update of $\beta$}
\label{sec:ratchet}

There remains to say how $\beta$ evolves. At each acceptance without
refreshment,
\begin{equation}
\beta \leftarrow \max\bigl(\beta,\sqrt{R+2}\bigr).
\label{eq:ratchet}
\end{equation}
At the end of each nonlinear phase, $\beta$ is reset to the floor value $2$.
The law
\eqref{eq:ratchet} has been chosen for the three properties which follow.

\begin{description}
\item[\emph{Monotonicity.}] $\beta$ is an increasing function of $R$, so it
      keeps the memory of the
      best performance reached. A sharp fall of $R$ then takes the
      step out of acceptance, even when $R$ is still larger than $2$.
\item[\emph{Departure from the floor.}] $\beta$ leaves the floor as soon as
      $R>2$, since $\sqrt{R+2}>2$ is equivalent to $R>2$. At the floor,
      $R=2$ is the boundary between acceptance and rejection, so the
      requirement starts to rise with the first step which does better
      than it.
\item[\emph{Slow growth.}] The growth is in $O(\sqrt{R})$, a slow growth being
      necessary here. Since $R$
      may become very large, a requirement which followed it would soon be
      out of reach, and nonlinear steps would be called although the
      predictor is good.
\end{description}

These three properties do not single out \eqref{eq:ratchet}: other increasing
laws of order $\sqrt{R}$ which leave the floor exactly at $R=2$ share them,
and the one retained here is the simplest of them.

Figure~\ref{fig:run} illustrates, on a schematic sequence of steps, how the
acceptance test, the nonlinear phases, the window and the threshold act
together.

\subsection{Special cases}
\label{sec:special}

Three situations call for a rule of their own, and they are gathered here.

Two of them are degenerate, and they are hardly ever encountered. When
$E_{\mathrm{SI}}=0$, the step has not moved the cell density and the ratio
$S$ is not defined; the step is accepted, the pairs are not fitted again, and
$\beta$ is left unchanged. When $E_{\mathrm{P}}=0$, the prediction has been
exact, $R$ is infinite, the step is an ordinary acceptance and $\beta$ is
updated to $2\beta$.

The third one is the stationary regime, in which the acceptance test loses its
meaning: $E_{\mathrm{SI}}$ and $E_{\mathrm{P}}$ fall to the level of the
round-off errors, and their ratio $S$ is then the ratio of two noises, which
may trigger spurious rejections and repeated nonlinear steps. A second test runs in parallel with it: setting
\begin{equation}
r^{n+1} = \frac{\|3u^{n+1}-4u^n+u^{n-1}\|_2}
               {2\Delta t\,\max\bigl(\|u^n\|_2,\varepsilon_0\bigr)},
\label{eq:stat}
\end{equation}
where $\varepsilon_0$ is a positive number which only guards the division,
the computation is declared stationary when $r^{n+1}\le\tau_s$, where
$\tau_s$ is a small tolerance;
since $r^{n+1}$ is a relative quantity, any value between $10^{-10}$ and
$10^{-6}$ is suitable. In the stationary
regime the predictor is set to $\max(u^n,0)$ and the step is accepted without
entering the acceptance test. Fitting a predictor on a solution which no
longer moves would consume time without improving anything, and a solution
which has reached a steady state often stays unchanged until the final time.

\subsection{The algorithm}

The complete method is summarized in the algorithm, in which $W$ denotes
the window. Every accepted level enters $W$ and its oldest level is dropped,
whatever the step which has produced it, but it joins $W$ only after it has
served for the validation.

\begin{algorithm}[!t]
\small
\caption{The P-LFLI algorithm}
\begin{algorithmic}
\State $\beta \gets 2$; $\texttt{stat} \gets \texttt{false}$
\State compute $u^1,\dots,u^5$ by nonlinear steps
  \Comment{initialization}
\State $W\gets(u^1,\dots,u^4)$; fit $(a_K,b_K)$ from $W$ by
  \eqref{eq:cramer} and \eqref{eq:duelcrit}, validated on $u^5$
\State $W\gets(u^2,\dots,u^5)$; $n\gets 5$
\While{$n<N$}
  \If{$\texttt{stat}$}
    \State $\tilde u^{n+1}\gets\max(u^n,0)$
  \Else
    \State compute $\tilde u^{n+1}$ by \eqref{eq:pred} and truncate it to
      $\max(\cdot,0)$
  \EndIf
  \State solve the linearized step \eqref{eq:cstep}--\eqref{eq:ustep} and obtain
    $u^{n+1}$
  \State update $\texttt{stat}$ from $r^{n+1}$ given by \eqref{eq:stat}
  \If{$\texttt{stat}$}
    \State $W\gets(u^{n-2},\dots,u^{n+1})$; $n\gets n+1$
      \Comment{accepted, stationary regime}
  \Else
    \State compute $E_{\mathrm{P}}$, $E_{\mathrm{SI}}$ and $S$ by
      \eqref{eq:ratio}
    \If{$E_{\mathrm{SI}}=0$}
      \State $W\gets(u^{n-2},\dots,u^{n+1})$; $n\gets n+1$
    \ElsIf{$S\le 1/\beta$} \Comment{acceptance}
      \State update $\beta$ by \eqref{eq:ratchet}, or $\beta\gets2\beta$ if
        $E_{\mathrm{P}}=0$
      \State fit $(a_K,b_K)$ again from $W$ by \eqref{eq:cramer} and
        \eqref{eq:duelcrit}, validated on $u^{n+1}$
      \State $W\gets(u^{n-2},\dots,u^{n+1})$; $n\gets n+1$
    \ElsIf{$S\le 1/2$} \Comment{acceptance with refreshment}
      \State $W\gets(u^{n-2},\dots,u^{n+1})$; $n\gets n+1$
      \State compute $u^{n+1},\dots,u^{n+4}$ by nonlinear steps;
        $W\gets(u^{n},\dots,u^{n+3})$
      \State fit $(a_K,b_K)$ again from $W$, validated on $u^{n+4}$;
        $W\gets(u^{n+1},\dots,u^{n+4})$; $\beta\gets 2$; $n\gets n+4$
    \Else \Comment{rejection}
      \State discard $u^{n+1}$ and compute $u^{n+1},\dots,u^{n+4}$ by
        nonlinear steps; $W\gets(u^{n},\dots,u^{n+3})$
      \State fit $(a_K,b_K)$ again from $W$, validated on $u^{n+4}$;
        $W\gets(u^{n+1},\dots,u^{n+4})$; $\beta\gets 2$; $n\gets n+4$
    \EndIf
  \EndIf
\EndWhile
\end{algorithmic}
\end{algorithm}

\FloatBarrier
\subsection{Existence of the numerical solution}
\label{sec:wellposed}

One modification of the nonlinear step is needed first. The second-order
backward differentiation formula does not preserve positivity: the right-hand
side of \eqref{eq:fiu} is
$m(K)\bigl(4u^n_K-u^{n-1}_K\bigr)/(2\Delta t)$, which may be negative even
when $u^n$ and $u^{n-1}$ are nonnegative, so that $u^{n+1}\ge0$ cannot be
guaranteed.
The source of \eqref{eq:fic} is then not defined at $u^{n+1}_K=-1$ and is
unbounded in its neighbourhood. We are therefore led to truncate it, and we
set
\begin{equation}
g(s) = \frac{s^+}{s^++1},
\qquad s^+ = \max(s,0),
\label{eq:g}
\end{equation}
a function which is $1$-Lipschitz continuous, satisfies $0\le g<1$ and
coincides with $s/(s+1)$ for $s\ge0$. In \eqref{eq:fic} the source is
replaced by $m(K)\,g(u^{n+1}_K)$, a substitution which changes nothing as
soon as $u^{n+1}$ is nonnegative: the two schemes have the same nonnegative
solutions. Such a truncation is common practice
in the mathematical analysis of BDF2 schemes, see
e.g. \cite{jungel2024}.

The substitution is confined to the nonlinear step, and the reason is worth
stating. At a linearized step the source is evaluated, not at the unknown,
but at the predictor, and the predictor has already been truncated by
$\max(\cdot,0)$ before the step is assembled, as Section \ref{sec:fit}
and the algorithm prescribe. Hence $\tilde u^{n+1}\ge0$ and
$\tilde u^{n+1}_K/(\tilde u^{n+1}_K+1)=g(\tilde u^{n+1}_K)$ already:
\eqref{eq:cstep} needs no modification. The truncation of the prediction,
which was introduced in Section \ref{sec:fit} to keep the predictor
admissible, is thus also what makes the linearized step need no repair, and
it is what the whole of this section rests on.

Whether the step is linearized or nonlinear, the chemoattractant is thus
governed by an equation of the form
\begin{equation}
-\sum_{\sigma\in\mathcal{E}_K}\tau_\sigma\,\mathrm{D}c_{K,\sigma}
 + m(K)\,c_K = m(K)\,\gamma_K,
\qquad K\in\mathcal{T},
\label{eq:cell}
\end{equation}
where the datum $\gamma\in X(\mathcal{T})$ satisfies $0\le\gamma<1$.

\begin{theorem}
\label{th:wp}
Let $\mathcal{T}$ be an admissible mesh of $\Omega$ and let
$\Delta t=T/N$ with $N\ge1$. Then the P-LFLI scheme
admits a discrete solution
$\bigl\{(u^n_K,c^n_K),\ K\in\mathcal{T},\ n=1,\dots,N\bigr\}$, where for all
$K\in\mathcal{T}$, $\sigma\in\mathcal{E}_K$ and $1\le n\le N$, we have
\begin{equation}
0\le c^{n}_K\le 1,
\qquad
\bigl|\mathrm{D}c^{n}_{K,\sigma}\bigr|\le 1,
\qquad
\bigl|\mathrm{Pe}^{n}_{K,\sigma}\bigr|\le \frac{\chi}{D_u}.
\label{eq:peclet}
\end{equation}
Moreover the mass is conserved: for $0\le n\le N$,
\begin{equation}
\sum_{K\in\mathcal{T}} m(K)\,u^n_K = \int_\Omega u_0(x)\,dx .
\label{eq:mass}
\end{equation}
\end{theorem}

\begin{proof}
We argue by induction. The existence of $(u^1,c^1)$, which is obtained with
the backward Euler quotient, and the bounds \eqref{eq:peclet} for $n=1$
follow from the discussion of the nonlinear step below, up to minor changes
on $A$ and $G$.

Let $n\ge1$ and assume that the numerical solution exists up to step $n$, the
predictor $\tilde u^{n+1}$ being then available as well.

\emph{The bounds \eqref{eq:peclet}.} The matrix of \eqref{eq:cell} has the diagonal entries
$m(K)+\sum_{\sigma\in\mathcal{E}^{\mathrm{int}}_K}\tau_\sigma$ and the
off-diagonal entries
$-\tau_\sigma$, hence the row sums $m(K)>0$: it is a strictly diagonally
dominant $Z$-matrix, therefore a nonsingular $M$-matrix, and its inverse is
nonnegative. Equation
\eqref{eq:cell} thus determines $c$ uniquely, and its right-hand side
being nonnegative, $c\ge0$; applying the matrix to
$\mathbf{1}-c$ gives $m(K)(1-\gamma_K)\ge0$, whence $c\le\mathbf{1}$. Then
$|\mathrm{D}c_{K,\sigma}|\le1$, and the definition of
$\mathrm{Pe}^{n+1}_{K,\sigma}$ in \eqref{eq:ilin} gives \eqref{eq:peclet}
for every $c^{n+1}$ obtained in this way.

\emph{The linearized step.} Equation \eqref{eq:cstep} is \eqref{eq:cell}
with $\gamma=g(\tilde u^{n+1})$ and determines $c^{n+1}$. Once $c^{n+1}$ is
known, \eqref{eq:ustep} is the linear system $Au^{n+1}=G$ with
\[
A_{KK} = \frac{3m(K)}{2\Delta t}
 + \sum_{\sigma\in\mathcal{E}^{\mathrm{int}}_K}\tau_\sigma D_u
   B\bigl(-\mathrm{Pe}^{n+1}_{K,\sigma}\bigr),
\qquad
A_{KL} = -\tau_\sigma D_u B\bigl(\mathrm{Pe}^{n+1}_{K,\sigma}\bigr),
\]
the second one for $\sigma=K|L$, the other entries being zero, and
\[
G_K = m(K)\,\frac{4u^n_K-u^{n-1}_K}{2\Delta t} .
\]
Since $B>0$ on $\mathbb{R}$, $A$ is a $Z$-matrix with positive diagonal.
Moreover $\mathrm{Pe}^{n+1}_{L,\sigma}=-\mathrm{Pe}^{n+1}_{K,\sigma}$, so
that $B(-\mathrm{Pe}^{n+1}_{L,\sigma})=B(\mathrm{Pe}^{n+1}_{K,\sigma})$ and
the entries of the column of $L$ add up to
\[
A_{LL} + \sum_{K\in\mathcal{N}(L)} A_{KL} = \frac{3m(L)}{2\Delta t} > 0 .
\]
As $A_{KL}\le0$, this is exactly the strict diagonal dominance of $A$ by
columns, which makes $A$ nonsingular. The system therefore determines
$u^{n+1}$ uniquely, and the step \eqref{eq:cstep}--\eqref{eq:ustep} has one
and only one solution $(c^{n+1},u^{n+1})$.

\emph{The nonlinear step.} The existence of a discrete solution is obtained
by following the proof of Filbet \cite{filbet2006}. Set
\[
\mathcal{C} = \bigl\{\,c\in X(\mathcal{T})\ :\ 0\le c_K\le1
 \ \text{ for all } K\in\mathcal{T}\,\bigr\},
\]
a nonempty convex compact subset of $X(\mathcal{T})$, and let
$c\in\mathcal{C}$. The matrix $A$ above is then determined, and it is
nonsingular, the argument just given using nothing of $c$ since $B>0$ on the
whole of $\mathbb{R}$; the system $A\,\bar u=G$, with the same right-hand
side $G$, therefore defines $\bar u\in X(\mathcal{T})$. Let $\bar c$ be the
solution of \eqref{eq:cell} with $\gamma=g(\bar u)$, and set
$\Lambda(c)=\bar c$. Then $0\le\bar c\le\mathbf{1}$, so that $\Lambda$ maps
$\mathcal{C}$ into itself, and $\Lambda$ is continuous there, the entries of
$A$ depending continuously on $c$ while $A$ stays invertible, $g$ being
continuous and \eqref{eq:cell} linear. Brouwer's fixed point theorem
therefore gives $c^{n+1}\in\mathcal{C}$ with $\Lambda(c^{n+1})=c^{n+1}$,
and, writing $u^{n+1}$ for the corresponding $\bar u$, the pair
$(u^{n+1},c^{n+1})$ solves \eqref{eq:fiu}--\eqref{eq:fic}.

\emph{The mass.} Summing \eqref{eq:ustep}, or \eqref{eq:fiu}, over the
control volumes makes the fluxes cancel in pairs, because
$F^{n+1}_{L,\sigma}=-F^{n+1}_{K,\sigma}$ on an interior edge and
$F^{n+1}_{K,\sigma}=0$ on a boundary one. Writing $M^n=\sum_K m(K)u^n_K$,
this gives $3M^{n+1}-4M^n+M^{n-1}=0$, together with $M^1=M^0$ at the first
step; hence $M^n=M^0=\int_\Omega u_0$ for every $n$, which is
\eqref{eq:mass}.
\end{proof}

\begin{remark}
The bounds \eqref{eq:peclet} hold for \emph{every} predictor: apart from the
truncation of Section \ref{sec:fit}, nothing in the proof uses the way
$\tilde u^{n+1}$ has been produced, so they are the same
at an acceptance, at an acceptance with refreshment and at a rejection, and
they do not depend on the size of the pairs $(a_K,b_K)$. The local P\'eclet
number of the edge is bounded by $\chi/D_u$ whatever the fit returns,
uniformly in $\Delta t$ and in $h$.
\end{remark}

A complete convergence analysis of the method is not undertaken here. It
will be the subject of a work in preparation, in which another class of
schemes of LFLI type will also be presented.

\subsection{Relation with the SSTLI method}\label{sec:sstli}

Three features of P-LFLI come from the selected steps training linearized
implicit (SSTLI) method of \cite{benzakour2020}.
The predictor is built from the levels which have already been computed, so
that another scheme must produce the first ones. The predictor is not rebuilt
at every step but at selected steps only, and the decision rests on a
comparison between $E_{\mathrm{P}}$ and $E_{\mathrm{SI}}$,
through a parameter $\beta>1$ which fixes how much smaller
$E_{\mathrm{P}}$ must be;
the acceptance of the test is, up to the definition of the
predictor,
the criterion on which the selected steps training algorithm of
\cite{benzakour2020} selects the
steps. Finally, the predictor is fitted on the discrete solution and not
derived from the equation, so that neither method depends on the model it is
applied to.

The differences are of three kinds. The predictor of \cite{benzakour2020} is
global. A single pair of weights and a bias, obtained by training a
single-layer network on the whole mesh, are used in every control volume. The
LFL predictor, on the contrary, gives a pair per control volume, obtained in
closed form and validated separately in each of them. The repair is different as
well: when the predictor of \cite{benzakour2020} fails, the network is
trained again, while here the method falls back on nonlinear steps, which is
what allows the accuracy of the fully implicit scheme to be approached rather
than the accuracy of a linearized scheme to be improved. The third difference
is the one we now discuss.

In \cite{benzakour2020}, $\beta$ is a constant chosen once and for all by the
user. The quality required from the predictor is thus fixed in advance, with
the two usual consequences: a value which is too small lets a predictor
survive long after it has become wrong, and a value which is too large calls
the expensive mechanism at almost every step. Moreover, the right value
depends on the model, on the chemotactic sensitivity and on the time step, so
that it has to be looked for anew on each problem.

Here, $\beta$ is not chosen: it follows the performance of the predictor. It
rises as that performance rises, and it returns to the floor value $2$ as
soon as the prediction fails. A requirement which stayed too small would let
poor predictions be accepted, and one which grew too large would refresh the
predictor when there is no need to. Since $\beta$ is set by what the
predictor has just done, it avoids both.

\begin{remark}
The method has been presented on the system \eqref{eq:pe}, but neither the
predictor \eqref{eq:pred} nor the acceptance test uses anything of that
system. The
fit \eqref{eq:cramer} only needs four levels of the unknown which drives the
nonlinearity and one more to validate the pair, the acceptance test only
needs the two norms \eqref{eq:ratio}, and the
linearized step only needs the equations to become linear once that unknown
is given. An LFL predictor can therefore be built for any coupled
nonlinear system which admits a decoupled linearized discretization, which is
what the three other models of Section \ref{sec:intro} will illustrate.
\end{remark}

\FloatBarrier

\section{Numerical tests}
\label{sec:num}

In this section, the nonlinear systems of FI and of the nonlinear steps of P-LFLI are solved
by Newton's method with an exact Jacobian matrix, and the iteration stops when \cite{kelley2003}
\begin{equation}
\|F(x_k)\| \le \tau_r\,\|F(x_0)\| + \tau_a ,
\label{eq:kelley}
\end{equation}
where $F$ is the residual, $x_0$ the starting point and $x_k$ the current
iterate. Unless otherwise stated,
$\tau_a=\tau_r=10^{-7}$. The schemes are implemented in Python, with
NumPy and SciPy, and all the computations are run on a single performance
core of an Intel Core i5-1335U processor, with 8~GB of RAM.

\subsection{Stripe patterns}
\label{sec:stripes}

The first two tests concern the model \eqref{eq:pe}--\eqref{eq:bc} on
$\Omega=(-7/2,7/2)\times(-35,35)$, with $D_u=1/4$. The mesh has
$35\times350$ squares of side $0.2$, so that
$\mathrm{card}(\mathcal{T})=12\,250$. As in \cite{benzakour2020}, the
initial cell density is a random perturbation of a central band,
\[
u_0(x) =
\begin{cases}
1+\alpha(x) & \text{if } x\in(-7/2,7/2)\times(-1,1),\\
1 & \text{otherwise},
\end{cases}
\]
where $\alpha$ is constant on each control volume and equal to the mean of
ten random numbers drawn from the uniform distribution on $[0,1]$. The two tests differ
by the chemotactic sensitivity and the final time: $\chi=2$ and $T=150$ in
Test 1, $\chi=8$ and $T=50$ in Test 2.

\begin{figure}[pos=!ht]
\centering
\includegraphics[width=\textwidth]{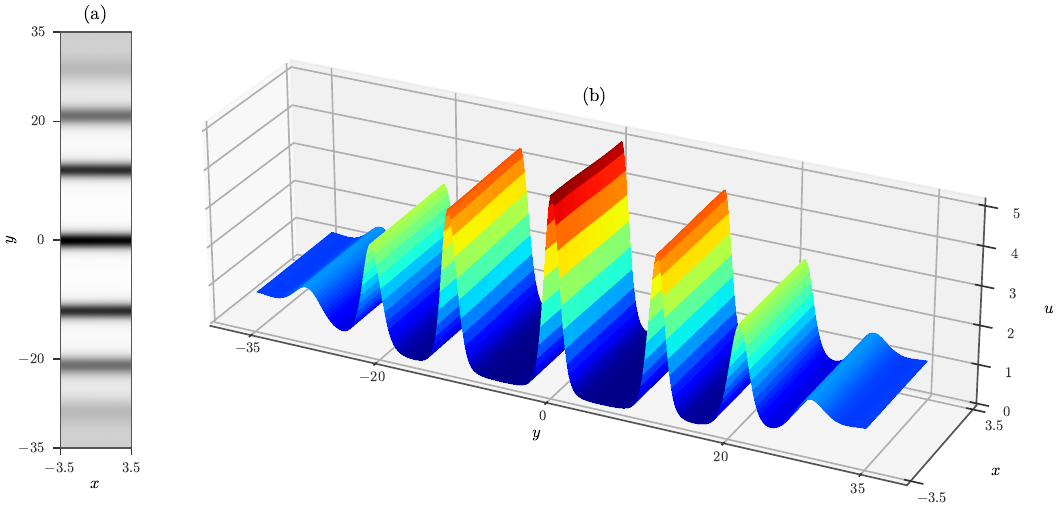}
\caption{Test 1: cell density $u$ at final time computed by P-LFLI with $\Delta t=0.01$. (a) Top view, darker for larger $u$. (b) Surface plot.}
\label{fig:t1sol}
\end{figure}

\paragraph{\textit{Test 1}}
The perturbation of the central band develops into a pattern of stripes
parallel to the $x$-axis, which covers the whole domain at the final time,
as shown in Fig.~\ref{fig:t1sol}.

\begin{figure}[pos=!ht]
\centering
\includegraphics[width=0.62\textwidth]{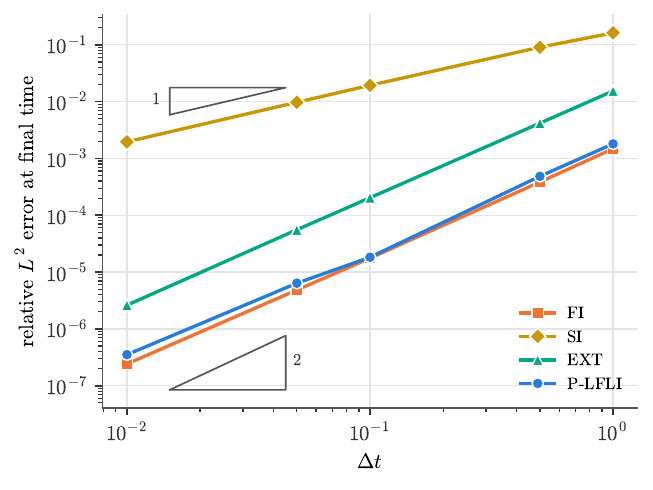}
\caption{Test 1: relative $L^2$ error at final time as a function of $\Delta t$.}
\label{fig:t1err}
\end{figure}

To compute the relative
$L^2$ error on $u$ at the final time, a reference solution is computed by FI on the same mesh with
$\Delta t=10^{-3}$. The errors are presented in
Table~\ref{tab:t1} and Fig.~\ref{fig:t1err}. FI, EXT and P-LFLI are of second order, with
observed orders between $1.5$ and $2.04$, whereas SI is of first order. The main observation is that P-LFLI nearly reaches the accuracy of FI at a cost close to that of EXT and SI. Its error stays within a factor $1.03$ to $1.45$ of the error
of FI for every time step, while its CPU time, which covers the solution phase only as for every
scheme, exceeds the CPU time of EXT by $25\%$ at $\Delta t=1$, by $5\%$ at $\Delta t=0.1$ and by $2\%$ at
$\Delta t=0.01$; FI is $3$ to $5.4$ times slower than P-LFLI. P-LFLI is
thus much more accurate than the two linearized schemes of
Section~\ref{sec:schemes} for almost the same cost: its error is $11.2$
times smaller than the error of EXT at $\Delta t=0.1$, and $5.6\cdot10^3$
times smaller than the error of SI at $\Delta t=0.01$. EXT and SI have
the same cost, as expected.

The cost of P-LFLI is explained by the column
Systems of Table~\ref{tab:t1}, where each linearized step counts for two systems of size $12\,250$ and each Newton iteration for one system of size $24\,500$. Table~\ref{tab:t1lfl} also shows that, except for the five nonlinear steps of the
start, every step is linearized and accepted; a single rejection occurs, at
$\Delta t=0.1$, and no refreshment is needed. P-LFLI therefore solves only
$10$ to $18$ systems of size $24\,500$, against one or two per time step for
FI, which needs on average two Newton iterations per step at $\Delta t=1$,
$1.9$ at $\Delta t=0.1$ and one at $\Delta t=0.01$.  The fitted pair wins the competition against EXT in
$66\%$ to $94\%$ of the fits. This percentage falls at the smallest time step,
probably because the increments of the solution become small and the two
predictions very close to each other; at $\Delta t=0.01$, EXT wins in one
fit out of three, without loss of accuracy for P-LFLI.

\begin{table}[pos=!ht]
\centering
\caption{Test 1: relative $L^2$ error at final time, CPU time and number of linear systems solved (Systems), of size $12\,250$ / $24\,500$.}
\label{tab:t1}
\footnotesize\setlength{\tabcolsep}{3pt}
\begin{tabular}{ccccccccccccc}
\hline
 & \multicolumn{3}{c}{SI} & \multicolumn{3}{c}{EXT} & \multicolumn{3}{c}{FI} & \multicolumn{3}{c}{P-LFLI} \\ \cmidrule(lr){2-4}\cmidrule(lr){5-7}\cmidrule(lr){8-10}\cmidrule(lr){11-13}
$\Delta t$ & Error & CPU (s) & Systems & Error & CPU (s) & Systems & Error & CPU (s) & Systems & Error & CPU (s) & Systems \\
\hline
1 & $1.62\mathrm{e}{-1}$ & 8 & 300/0 & $1.54\mathrm{e}{-2}$ & 8 & 300/0 & $1.48\mathrm{e}{-3}$ & 48 & 0/301 & $1.81\mathrm{e}{-3}$ & 10 & 290/11 \\
0.5 & $9.06\mathrm{e}{-2}$ & 15 & 600/0 & $4.18\mathrm{e}{-3}$ & 16 & 600/0 & $3.85\mathrm{e}{-4}$ & 95 & 0/601 & $4.85\mathrm{e}{-4}$ & 18 & 590/11 \\
0.1 & $1.93\mathrm{e}{-2}$ & 76 & 3000/0 & $2.04\mathrm{e}{-4}$ & 76 & 3000/0 & $1.76\mathrm{e}{-5}$ & 434 & 0/2842 & $1.82\mathrm{e}{-5}$ & 80 & 2984/18 \\
0.05 & $9.74\mathrm{e}{-3}$ & 152 & 6000/0 & $5.56\mathrm{e}{-5}$ & 153 & 6000/0 & $4.83\mathrm{e}{-6}$ & 803 & 0/5204 & $6.37\mathrm{e}{-6}$ & 157 & 5990/10 \\
0.01 & $1.96\mathrm{e}{-3}$ & 768 & 30000/0 & $2.62\mathrm{e}{-6}$ & 768 & 30000/0 & $2.42\mathrm{e}{-7}$ & 2344 & 0/15051 & $3.52\mathrm{e}{-7}$ & 783 & 29990/10 \\
\hline
\end{tabular}
\end{table}

\begin{table}[pos=!ht]
\centering
\caption{Test 1: P-LFLI, outcomes of the competition and of the acceptance test.}
\label{tab:t1lfl}
\small
\begin{tabular}{cccc}
\hline
$\Delta t$ & Fitted pair (\%) & EXT (\%) & Accept. / refresh. / reject. \\
\hline
1 & 89.0 & 11.0 & 145 / 0 / 0 \\
0.5 & 94.1 & 5.9 & 295 / 0 / 0 \\
0.1 & 89.2 & 10.8 & 1491 / 0 / 1 \\
0.05 & 85.1 & 14.9 & 2995 / 0 / 0 \\
0.01 & 66.0 & 34.0 & 14995 / 0 / 0 \\
\hline
\end{tabular}
\end{table}

Finally, Test 1 is used to measure the part of the locally fitted
linearization in the accuracy of P-LFLI, and to rule out the hypothesis that
this accuracy comes only from the Newton iterations. For this purpose, P-LFLI
is compared with the SSTLI method of \cite{benzakour2020} (see
Section~\ref{sec:sstli}), whose predictor is global: a single triplet
$(w_1,w_2,w_0)$, the same for all control volumes, gives
\[
\tilde u^{n+1}_K=w_1u^{n-1}_K+w_2u^n_K+w_0,\qquad K\in\mathcal{T},
\]
a negative value being replaced by $u^n_K$. The triplet is fitted on the last
three computed levels, and it is fitted again only at the steps selected by
the two criteria of \cite{benzakour2020}, which involve a constant parameter
$\beta>1$; between two fits, it is kept unchanged. The test is thus a
comparison between a global fit and a local fit. To isolate this difference,
SSTLI is placed in the same conditions as P-LFLI: same discretization in space
and time, same linearized step, same five nonlinear steps at the start. The comparison is carried out at the time steps where P-LFLI
has neither refreshment nor rejection (Table~\ref{tab:t1lfl}), so that both
methods solve exactly the same linear systems. Three values of
$\beta$ are used: $\beta=10$, the value of \cite{benzakour2020}, $10^3$ and
$10^6$.

The results are given in Table~\ref{tab:t1sstli}. For all values of
$\beta$, SSTLI is less accurate than P-LFLI, by a factor $3.7$ to $117$. The
suitable value of $\beta$ is not known in advance. With $\beta=10$, the
triplet is fitted only four to six times over the whole computation, and
SSTLI is even less accurate than EXT at every time step
(Table~\ref{tab:t1}). The error decreases as $\beta$ increases, and the best
version is obtained with $\beta=10^6$, for which the criteria select every
step: SSTLI then coincides with the ESTLI method of \cite{benzakour2020}, in
which the predictor is fitted at each step. This differs from the results of
\cite{benzakour2020}, obtained with the backward Euler scheme and a start by
semi-implicit steps, where SSTLI with $\beta=10$ and ESTLI give very close
errors. A constant $\beta$ cannot therefore suit every situation, which shows
the importance of the adaptive $\beta$ of P-LFLI.

Even with the same nonlinear steps at the start and a fit at each step,
SSTLI is only slightly more accurate than EXT: its error is $1.1$ to $2.3$
times smaller than the error of EXT. The Newton iterations alone do not
explain the accuracy of P-LFLI, and the LFL is its main factor.

\begin{table}[pos=!ht]
\centering
\caption{Test 1: relative $L^2$ error at final time of SSTLI for three values of $\beta$, and ratio of this error to the error of P-LFLI.}
\label{tab:t1sstli}
\small
\begin{tabular}{ccccccc}
\hline
 & \multicolumn{2}{c}{$\beta=10$} & \multicolumn{2}{c}{$\beta=10^3$} & \multicolumn{2}{c}{$\beta=10^6$} \\ \cmidrule(lr){2-3}\cmidrule(lr){4-5}\cmidrule(lr){6-7}
$\Delta t$ & Error & Ratio & Error & Ratio & Error & Ratio \\
\hline
1 & $2.20\mathrm{e}{-2}$ & 12.2 & $6.68\mathrm{e}{-3}$ & 3.7 & $6.68\mathrm{e}{-3}$ & 3.7 \\
0.5 & $6.35\mathrm{e}{-3}$ & 13.1 & $1.92\mathrm{e}{-3}$ & 4.0 & $1.92\mathrm{e}{-3}$ & 4.0 \\
0.05 & $7.45\mathrm{e}{-4}$ & 117 & $3.70\mathrm{e}{-5}$ & 5.8 & $3.50\mathrm{e}{-5}$ & 5.5 \\
0.01 & $1.41\mathrm{e}{-5}$ & 40.1 & $4.08\mathrm{e}{-6}$ & 11.6 & $2.40\mathrm{e}{-6}$ & 6.8 \\
\hline
\end{tabular}
\end{table}

\begin{figure}[pos=!ht]
\centering
\includegraphics[width=\textwidth]{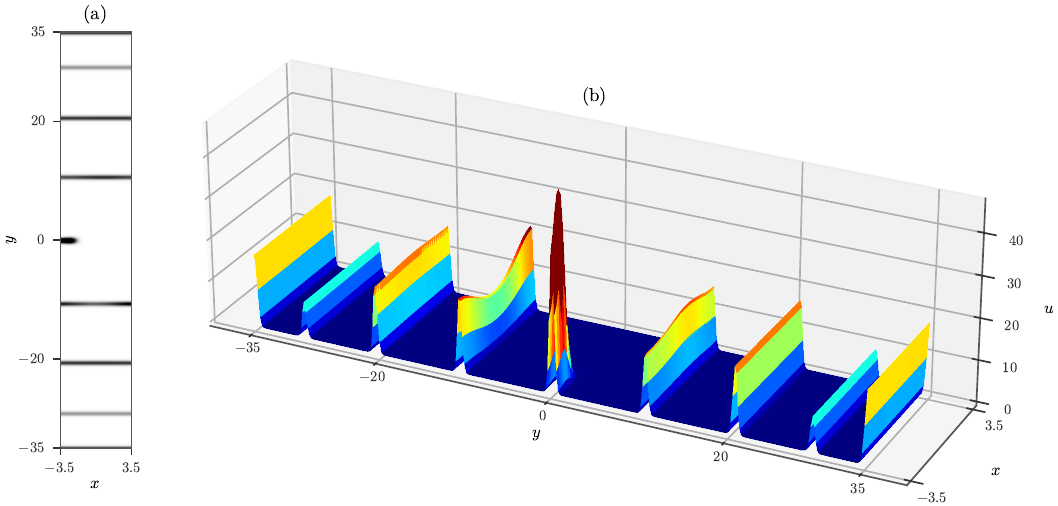}
\caption{Test 2: cell density $u$ at final time computed by P-LFLI with $\Delta t=0.005$. (a) Top view. (b) Surface plot.}
\label{fig:t2sol}
\end{figure}

\FloatBarrier
\paragraph{\textit{Test 2}}
The larger chemotactic sensitivity makes the dynamics faster and the
aggregation stronger. The reference solution is computed with $\Delta t=5\cdot10^{-4}$ and the Newton
tolerances $\tau_a=\tau_r=10^{-9}$. At the final time, the stripes are sharper than in
Test 1, and the cells also aggregate at the boundary, near the point
$(-3.5,0)$ (Fig.~\ref{fig:t2sol}). For the time steps larger than $0.1$,
Newton's method of FI does not converge, and neither does P-LFLI, whose
start relies on it; the time steps are therefore taken in
$\{0.1,0.05,0.01,0.005\}$.

\begin{figure}[pos=!ht]
\centering
\includegraphics[width=0.62\textwidth]{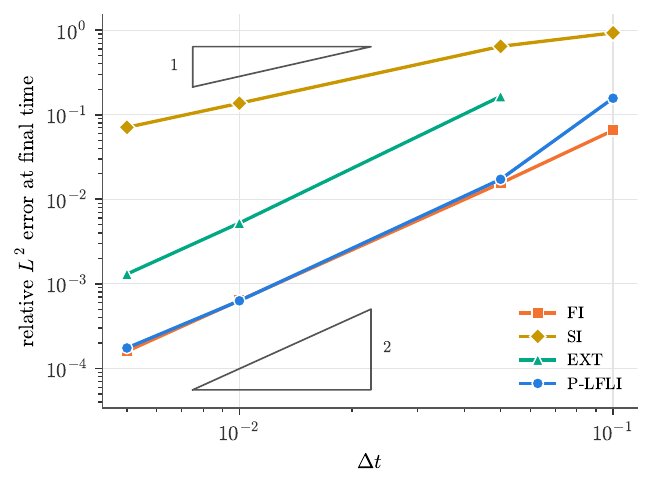}
\caption{Test 2: relative $L^2$ error at final time as a function of $\Delta t$. EXT has no point at $\Delta t=0.1$, where its solution is spurious.}
\label{fig:t2err}
\end{figure}

The conclusions of Test 1 hold again (Table~\ref{tab:t2} and
Fig.~\ref{fig:t2err}). For $\Delta t\le0.05$, the error of P-LFLI is
within a factor $0.99$ to $1.11$ of the error of FI, and its CPU time
exceeds the CPU time of EXT by $37\%$ at $\Delta t=0.05$ and by $3.5\%$ at
$\Delta t=0.005$. Its error is $9.6$ times smaller than the error of EXT at
$\Delta t=0.05$ and $407$ times smaller than the error of SI at
$\Delta t=0.005$. The gain over FI is larger than in Test 1: FI is $8.6$ to
$14.5$ times slower than P-LFLI, since it needs two to three Newton
iterations per step. At the largest time step, $\Delta t=0.1$, the error of P-LFLI is $2.4$ times the error of
FI, but it remains $5.9$ times smaller than the error of SI, for $12\%$ of
the CPU time of FI. EXT, on the other hand, reaches the final time with a
spurious solution: its relative error is $1.60$, and the maximum of its
cell density is $207.5$, against $47.0$ for the reference solution.

\begin{figure}[pos=!ht]
\centering
\includegraphics[width=\textwidth]{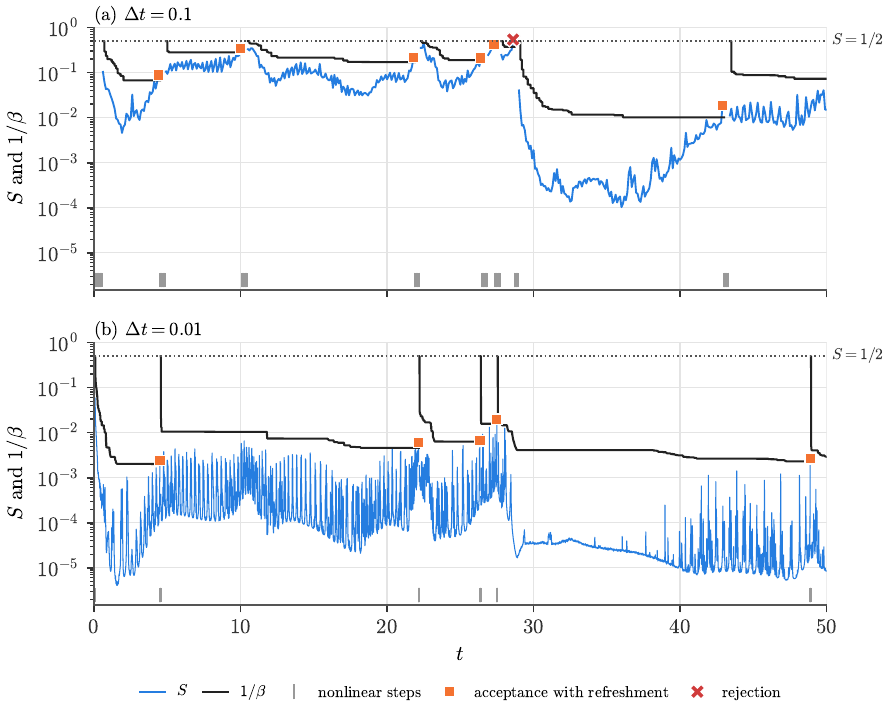}
\caption{Test 2, P-LFLI: ratio $S$ and threshold $1/\beta$ at each acceptance test, on a logarithmic scale, for (a) $\Delta t=0.1$ and (b) $\Delta t=0.01$. A step is accepted when $S\le1/\beta$, accepted with refreshment when $1/\beta<S\le1/2$, and rejected when $S>1/2$; each refreshment or rejection is followed by a nonlinear phase, after which $1/\beta$ restarts from $1/2$.}
\label{fig:t2S}
\end{figure}

Table~\ref{tab:t2lfl} shows that the acceptance test is now active: three
to six refreshments occur, and a single rejection at $\Delta t=0.1$, so
that P-LFLI solves $34$ to $91$ systems of size $24\,500$, still far from
the $1\,337$ to $20\,000$ systems of FI. The fitted pair wins $83\%$ to
$93\%$ of the fits. Figure~\ref{fig:t2S} shows the ratio $S$ and the threshold $1/\beta$ at each
acceptance test for $\Delta t=0.1$ and $\Delta t=0.01$. After each nonlinear
phase, $1/\beta$ starts from $1/2$ and decreases as long as the predictor
performs well. The refreshments occur at nearly the same times for both time
steps, which indicates that they are triggered by the evolution of the
solution. For $\Delta t=0.01$, $1/\beta$ falls to a few $10^{-3}$, so that
peaks of $S$ far below $1/2$ suffice to trigger a refreshment. For
$\Delta t=0.1$, $S$ remains larger and $\beta$ smaller, and the single
rejection occurs at $t\approx28.6$, where $S$ reaches $0.54$.

Finally, Table~\ref{tab:t2tol} gives the results obtained with the tighter
tolerances $\tau_a=\tau_r=10^{-9}$. The errors of FI change by less than
$3\cdot10^{-4}\,\%$, and those of P-LFLI by less than $6\cdot10^{-2}\,\%$,
whereas the number of Newton iterations increases by up to $14\%$ for FI
and $11\%$ for P-LFLI; at $\Delta t=0.005$, both computations are
unchanged. A tighter tolerance thus does not make FI more accurate than P-LFLI,
the ratio of their errors being unchanged: the errors are dominated by the
time discretization, and the tolerance $10^{-7}$ is sufficient.

\begin{table}[pos=!ht]
\centering
\caption{Test 2 with the Newton tolerance $10^{-7}$: relative $L^2$ error at final time, CPU time and number of linear systems solved (Systems), of size $12\,250$ / $24\,500$.}
\label{tab:t2}
\footnotesize\setlength{\tabcolsep}{3pt}
\begin{tabular}{ccccccccccccc}
\hline
 & \multicolumn{3}{c}{SI} & \multicolumn{3}{c}{EXT} & \multicolumn{3}{c}{FI} & \multicolumn{3}{c}{P-LFLI} \\ \cmidrule(lr){2-4}\cmidrule(lr){5-7}\cmidrule(lr){8-10}\cmidrule(lr){11-13}
$\Delta t$ & Error & CPU (s) & Systems & Error & CPU (s) & Systems & Error & CPU (s) & Systems & Error & CPU (s) & Systems \\
\hline
0.1 & $9.29\mathrm{e}{-1}$ & 25 & 1000/0 & \multicolumn{3}{c}{spurious} & $6.52\mathrm{e}{-2}$ & 481 & 0/1337 & $1.57\mathrm{e}{-1}$ & 56 & 936/91 \\
0.05 & $6.43\mathrm{e}{-1}$ & 51 & 2000/0 & $1.65\mathrm{e}{-1}$ & 51 & 2000/0 & $1.55\mathrm{e}{-2}$ & 896 & 0/2394 & $1.72\mathrm{e}{-2}$ & 70 & 1958/54 \\
0.01 & $1.37\mathrm{e}{-1}$ & 252 & 10000/0 & $5.24\mathrm{e}{-3}$ & 252 & 10000/0 & $6.36\mathrm{e}{-4}$ & 3833 & 0/10000 & $6.31\mathrm{e}{-4}$ & 278 & 9950/50 \\
0.005 & $7.09\mathrm{e}{-2}$ & 507 & 20000/0 & $1.31\mathrm{e}{-3}$ & 513 & 20000/0 & $1.59\mathrm{e}{-4}$ & 7691 & 0/20000 & $1.74\mathrm{e}{-4}$ & 531 & 19966/34 \\
\hline
\end{tabular}
\end{table}

\begin{table}[pos=!ht]
\centering
\caption{Test 2: P-LFLI, outcomes of the competition and of the acceptance test.}
\label{tab:t2lfl}
\small
\begin{tabular}{cccc}
\hline
$\Delta t$ & Fitted pair (\%) & EXT (\%) & Accept. / refresh. / reject. \\
\hline
0.1 & 92.9 & 7.1 & 461 / 6 / 1 \\
0.05 & 92.7 & 7.3 & 975 / 4 / 0 \\
0.01 & 87.6 & 12.4 & 4970 / 5 / 0 \\
0.005 & 82.7 & 17.3 & 9980 / 3 / 0 \\
\hline
\end{tabular}
\end{table}

\begin{table}[pos=!ht]
\centering
\caption{Test 2 with the Newton tolerance $10^{-9}$: relative $L^2$ error at final time and number of systems of size $24\,500$ for FI and P-LFLI, with their relative variation $\delta=(X_{10^{-9}}-X_{10^{-7}})/X_{10^{-7}}$, where $X_{\tau}$ denotes the value obtained with the tolerance $\tau$.}
\label{tab:t2tol}
\small\setlength{\tabcolsep}{4pt}
\begin{tabular}{ccccccccc}
\hline
 & \multicolumn{4}{c}{FI} & \multicolumn{4}{c}{P-LFLI} \\ \cmidrule(lr){2-5}\cmidrule(lr){6-9}
$\Delta t$ & Error & $\delta$ (\%) & Systems & $\delta$ (\%) & Error & $\delta$ (\%) & Systems & $\delta$ (\%) \\
\hline
0.1 & $6.52\mathrm{e}{-2}$ & $-2.1\mathrm{e}{-4}$ & 1412 & $+5.61$ & $1.57\mathrm{e}{-1}$ & $-3.7\mathrm{e}{-2}$ & 101 & $+10.99$ \\
0.05 & $1.55\mathrm{e}{-2}$ & $-2.9\mathrm{e}{-4}$ & 2719 & $+13.58$ & $1.72\mathrm{e}{-2}$ & $-5.9\mathrm{e}{-2}$ & 59 & $+9.26$ \\
0.01 & $6.36\mathrm{e}{-4}$ & $-1.5\mathrm{e}{-5}$ & 10116 & $+1.16$ & $6.31\mathrm{e}{-4}$ & $-1.3\mathrm{e}{-5}$ & 54 & $+8.00$ \\
0.005 & $1.59\mathrm{e}{-4}$ & 0 & 20000 & 0 & $1.74\mathrm{e}{-4}$ & 0 & 34 & 0 \\
\hline
\end{tabular}
\end{table}

\FloatBarrier

\subsection{Ring patterns}
\label{sec:rings}

\paragraph{\textit{Test 3}}
This test concerns the model \eqref{eq:growth} with the cubic growth term
$f(u)=u^2(1-u)$, on $\Omega=(-8,8)^2$, with $D_u=1/16$, $\lambda=32$,
$\chi=7.2$ and $T=20$; these data, the cubic growth term and the initial
concentration $c_0=1/32$ are those of \cite{hai2009}, for which this value of
$\chi$ produces swarm rings. The mesh has
$100\times100$ squares of side $0.16$, so that
$\mathrm{card}(\mathcal{T})=10\,000$. The initial cell density is a random
perturbation of a small central disk,
\[
u_0(x) =
\begin{cases}
1+\alpha(x) & \text{if } |x|<0.7,\\
1 & \text{otherwise},
\end{cases}
\qquad
c_0 = 1/32,
\]
with $\alpha$ defined as in Section~\ref{sec:stripes}.

The schemes of Sections~\ref{sec:schemes} and~\ref{sec:lfl} are transposed
to \eqref{eq:growth} as follows. The equation for $c$ being now
parabolic, both equations of FI contain the BDF2 quotient:
\begin{align}
&m(K)\,\frac{3u^{n+1}_K - 4u^n_K + u^{n-1}_K}{2\Delta t}
 + \sum_{\sigma\in\mathcal{E}_K} F^{n+1}_{K,\sigma}
 = m(K)\,\bigl(u^{n+1}_K\bigr)^2\bigl(1-u^{n+1}_K\bigr),
\label{eq:fi3u}\\[4pt]
&m(K)\,\frac{3c^{n+1}_K - 4c^n_K + c^{n-1}_K}{2\Delta t}
 -\sum_{\sigma\in\mathcal{E}_K}\tau_\sigma\,\mathrm{D}c^{n+1}_{K,\sigma}
 + \lambda\,m(K)\,c^{n+1}_K
 = m(K)\,u^{n+1}_K .
\label{eq:fi3c}
\end{align}
In the linearized step, the source of \eqref{eq:fi3c} is evaluated from the
predictor, and the growth term of \eqref{eq:fi3u} is linearized as
\begin{equation}
\bigl(u^{n+1}_K\bigr)^2\bigl(1-u^{n+1}_K\bigr)
\approx \bigl(\tilde u^{n+1}_K\bigr)^2
      - \bigl(\tilde u^{n+1}_K\bigr)^2 u^{n+1}_K ,
\label{eq:pm}
\end{equation}
so that the step reads
\begin{align}
&m(K)\,\frac{3c^{n+1}_K - 4c^n_K + c^{n-1}_K}{2\Delta t}
 -\sum_{\sigma\in\mathcal{E}_K}\tau_\sigma\,\mathrm{D}c^{n+1}_{K,\sigma}
 + \lambda\,m(K)\,c^{n+1}_K
 = m(K)\,\tilde u^{n+1}_K ,
\label{eq:l3c}\\[4pt]
&m(K)\,\frac{3u^{n+1}_K - 4u^n_K + u^{n-1}_K}{2\Delta t}
 + \sum_{\sigma\in\mathcal{E}_K} F^{n+1}_{K,\sigma}
 + m(K)\,\bigl(\tilde u^{n+1}_K\bigr)^2 u^{n+1}_K
 = m(K)\,\bigl(\tilde u^{n+1}_K\bigr)^2 .
\label{eq:l3u}
\end{align}
As in Section~\ref{sec:schemes}, \eqref{eq:l3c} is solved first, and
\eqref{eq:l3u} is then linear in $u^{n+1}$. The production part of the
growth term is thus treated explicitly, as a nonnegative source, and its
saturation part implicitly, as a nonnegative contribution to the diagonal.
SI, EXT and P-LFLI differ again by the predictor alone, and $c^{n+1}$ is
always computed afresh, so that only $u$ is predicted. 

\begin{figure}[pos=!ht]
\centering
\includegraphics[width=\textwidth]{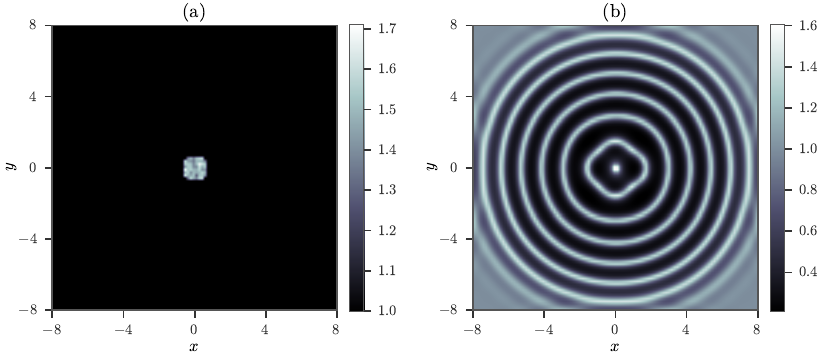}
\caption{Test 3: top views of the cell density $u$. (a) Initial condition. (b) Final time, computed by P-LFLI with $\Delta t=0.01$.}
\label{fig:t3sol}
\end{figure}

The reference solution is computed with $\Delta t=10^{-4}$. The
perturbation of the central disk develops into concentric rings
around a central peak (Fig.~\ref{fig:t3sol}). For every time step, the
cell density computed by P-LFLI never falls below $0.21$ during the
computation, and its maximum at the final time is about $1.6$.

\begin{figure}[pos=!ht]
\centering
\includegraphics[width=0.62\textwidth]{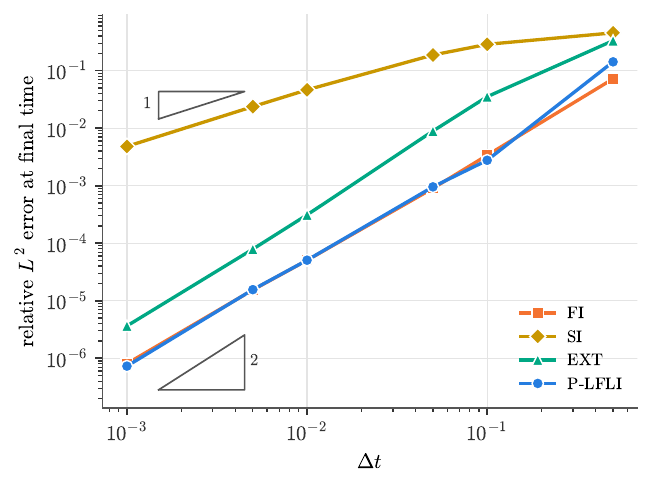}
\caption{Test 3: relative $L^2$ error at final time as a function of $\Delta t$.}
\label{fig:t3err}
\end{figure}

The conclusions of the stripe patterns are confirmed on this second model
(Table~\ref{tab:t3} and Fig.~\ref{fig:t3err}). FI, EXT and P-LFLI are of
second order, with observed orders between $1.5$ and $2.1$ for $\Delta t\le0.1$, and SI tends to
the first order. For $\Delta t\le0.1$, the error of P-LFLI is within a
factor $0.82$ to $1.06$ of the error of FI, P-LFLI being even slightly more
accurate at $\Delta t=0.1$ and $\Delta t=0.001$, while its CPU time exceeds
the CPU time of EXT by $18\%$ at $\Delta t=0.1$ and by about $2\%$ for
$\Delta t\le0.005$; FI is $3.2$ to $6.6$ times slower. The error of P-LFLI
is $12.7$ times smaller than the error of EXT at $\Delta t=0.1$, and
$6.6\cdot10^3$ times smaller than the error of SI at $\Delta t=0.001$.
Table~\ref{tab:t3lfl} shows that, for $\Delta t\le0.1$, the only nonlinear
steps are those of the start, which cost $10$ or $11$ systems of size
$20\,000$, whereas four refreshments occur at the largest time step,
$\Delta t=0.5$, where the error of P-LFLI is twice the error of FI. For $\Delta t\le0.1$, the fitted pair wins $56\%$ to
$81\%$ of the fits, this percentage falling again at the smallest time steps.

\begin{table}[pos=!ht]
\centering
\caption{Test 3: relative $L^2$ error at final time, CPU time and number of linear systems solved (Systems), of size $10\,000$ / $20\,000$.}
\label{tab:t3}
\footnotesize\setlength{\tabcolsep}{3pt}
\begin{tabular}{ccccccccccccc}
\hline
 & \multicolumn{3}{c}{SI} & \multicolumn{3}{c}{EXT} & \multicolumn{3}{c}{FI} & \multicolumn{3}{c}{P-LFLI} \\ \cmidrule(lr){2-4}\cmidrule(lr){5-7}\cmidrule(lr){8-10}\cmidrule(lr){11-13}
$\Delta t$ & Error & CPU (s) & Systems & Error & CPU (s) & Systems & Error & CPU (s) & Systems & Error & CPU (s) & Systems \\
\hline
0.5 & $4.54\mathrm{e}{-1}$ & 2 & 80/0 & $3.32\mathrm{e}{-1}$ & 2 & 80/0 & $7.20\mathrm{e}{-2}$ & 21 & 0/121 & $1.42\mathrm{e}{-1}$ & 12 & 38/64 \\
0.1 & $2.87\mathrm{e}{-1}$ & 10 & 400/0 & $3.52\mathrm{e}{-2}$ & 10 & 400/0 & $3.38\mathrm{e}{-3}$ & 66 & 0/401 & $2.77\mathrm{e}{-3}$ & 11 & 390/11 \\
0.05 & $1.87\mathrm{e}{-1}$ & 19 & 800/0 & $8.91\mathrm{e}{-3}$ & 19 & 800/0 & $9.00\mathrm{e}{-4}$ & 132 & 0/801 & $9.55\mathrm{e}{-4}$ & 21 & 790/11 \\
0.01 & $4.63\mathrm{e}{-2}$ & 96 & 4000/0 & $3.11\mathrm{e}{-4}$ & 96 & 4000/0 & $5.05\mathrm{e}{-5}$ & 659 & 0/4000 & $5.07\mathrm{e}{-5}$ & 99 & 3990/10 \\
0.005 & $2.37\mathrm{e}{-2}$ & 192 & 8000/0 & $7.89\mathrm{e}{-5}$ & 191 & 8000/0 & $1.54\mathrm{e}{-5}$ & 1285 & 0/7780 & $1.56\mathrm{e}{-5}$ & 195 & 7990/10 \\
0.001 & $4.82\mathrm{e}{-3}$ & 1023 & 40000/0 & $3.65\mathrm{e}{-6}$ & 1023 & 40000/0 & $8.07\mathrm{e}{-7}$ & 3346 & 0/20094 & $7.30\mathrm{e}{-7}$ & 1046 & 39990/10 \\
\hline
\end{tabular}
\end{table}

\begin{table}[pos=!ht]
\centering
\caption{Test 3: P-LFLI, outcomes of the competition and of the acceptance test.}
\label{tab:t3lfl}
\small
\begin{tabular}{cccc}
\hline
$\Delta t$ & Fitted pair (\%) & EXT (\%) & Accept. / refresh. / reject. \\
\hline
0.5 & 87.5 & 12.5 & 15 / 4 / 0 \\
0.1 & 78.6 & 21.4 & 195 / 0 / 0 \\
0.05 & 80.7 & 19.3 & 395 / 0 / 0 \\
0.01 & 73.7 & 26.3 & 1995 / 0 / 0 \\
0.005 & 70.7 & 29.3 & 3995 / 0 / 0 \\
0.001 & 55.6 & 44.4 & 19995 / 0 / 0 \\
\hline
\end{tabular}
\end{table}

\FloatBarrier

\subsection{Spot patterns}
\label{sec:spots}

\paragraph{\textit{Test 4}}
This test concerns the model \eqref{eq:liquid} on $\Omega=(0,10)^2$, with parameters
$\alpha=80$, $d_u=1$, $d_v=0.33$, $\mu w=\sigma=1$ and $T=3$, as in
\cite{chertock2008}. The mesh has $100\times100$ squares of side $0.1$, so
that $\mathrm{card}(\mathcal{T})=10\,000$. The initial data are a random
perturbation of the uniform state $u=1$,
\[
u_0(x)=0.9+0.2\,\xi(x),\qquad v_0=0,
\]
where $\xi$ is constant on each control volume and equal to the mean of ten
random numbers drawn from the uniform distribution on $[0,1]$.

Since $\alpha\nabla v/(1+v)^2=\nabla\Phi(v)$ with $\Phi(v)=\alpha v/(1+v)$,
the flux of $u$ is again the flux \eqref{eq:ilin}, with $D_u$ replaced by
$d_u$ and the P\'eclet number by
\begin{equation}
\mathrm{Pe}^{n+1}_{K,\sigma}=\frac{\Phi(v^{n+1}_L)-\Phi(v^{n+1}_K)}{d_u},
\qquad \sigma=K|L .
\label{eq:pe4}
\end{equation}
Writing $G(s)=\mu w\,s^2/(\sigma+s^2)$ for the production of the chemoattractant, the linearized step reads
\begin{align}
&m(K)\,\frac{3v^{n+1}_K - 4v^n_K + v^{n-1}_K}{2\Delta t}
 - d_v\sum_{\sigma\in\mathcal{E}_K}\tau_\sigma\,\mathrm{D}v^{n+1}_{K,\sigma}
 = m(K)\,G\bigl(\tilde u^{n+1}_K\bigr),
\label{eq:l4v}\\[4pt]
&m(K)\,\frac{3u^{n+1}_K - 4u^n_K + u^{n-1}_K}{2\Delta t}
 + \sum_{\sigma\in\mathcal{E}_K} F^{n+1}_{K,\sigma} = 0,
\label{eq:l4u}
\end{align}
where $\tilde u^{n+1}$ is the predictor of each scheme, defined as in
Sections~\ref{sec:schemes} and~\ref{sec:lfl}.
Equation \eqref{eq:l4v} is solved first; once
$v^{n+1}$ is known, the P\'eclet numbers \eqref{eq:pe4} are determined, and
\eqref{eq:l4u} is linear in $u^{n+1}$. FI solves \eqref{eq:l4v}--\eqref{eq:l4u} together,
with $\tilde u^{n+1}$ replaced by $u^{n+1}$, and, as in Test~3, only $u$ is
predicted by SI, EXT and P-LFLI.

\begin{figure}[pos=!ht]
\centering
\includegraphics[width=\textwidth]{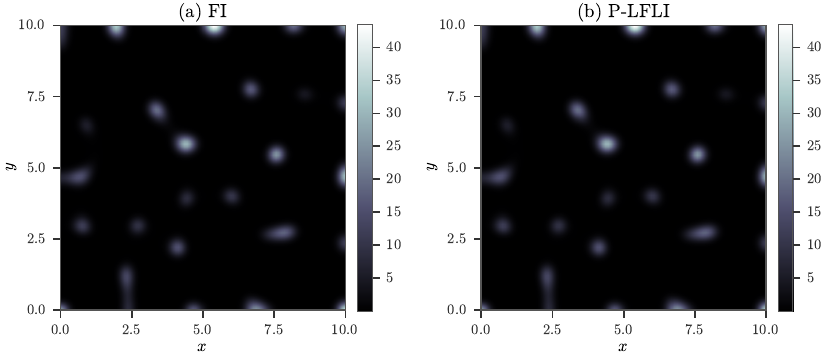}
\caption{Test 4: top views of the cell density $u$ at final time computed with $\Delta t=5\cdot10^{-4}$. (a) FI. (b) P-LFLI.}
\label{fig:t4sol}
\end{figure}

The reference solution is computed by FI with $\Delta t=10^{-5}$. The perturbation
develops into isolated spots, in which the cell density reaches about $43.5$
at the final time (see Fig.~\ref{fig:t4sol}).

\begin{figure}[pos=!ht]
\centering
\includegraphics[width=0.62\textwidth]{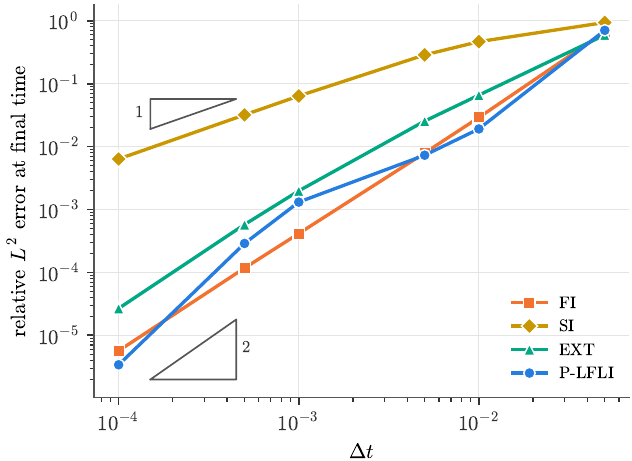}
\caption{Test 4: relative $L^2$ error at final time as a function of $\Delta t$.}
\label{fig:t4err}
\end{figure}

The errors are given in Table~\ref{tab:t4} and drawn in Fig.~\ref{fig:t4err}. The observed orders, computed from the errors at two successive time steps, lie between $1.82$ and $1.94$ for FI, EXT approaches the second order only at the smallest time steps, and SI tends to the first order. At $\Delta t=0.05$, no scheme resolves the solution, all the errors exceeding $0.59$.

The behaviour of P-LFLI is less regular than in
the previous tests. Its error is close to the error of FI at
$\Delta t=0.05$ and $\Delta t=0.005$, with ratios $1.06$ and $0.92$, and P-LFLI clearly outperforms FI at $\Delta t=0.01$ and
$\Delta t=10^{-4}$, where its error
is only $0.66$ and $0.60$ times the error of FI. At $\Delta t=10^{-3}$ and $\Delta t=5\cdot10^{-4}$, on
the contrary, FI is clearly more accurate, the error of P-LFLI being $3.2$
and $2.5$ times larger. For $\Delta t\le0.01$, P-LFLI remains clearly more accurate than EXT and SI for an almost equal CPU time, while FI is $6.1$ to $8.1$ times slower. Table~\ref{tab:t4lfl}
shows that the acceptance test intervenes only twice, with a refreshment at
$\Delta t=0.05$ and a rejection at $\Delta t=0.005$, and that the fitted
pair wins $80\%$ to $99.8\%$ of the fits.

On the whole, P-LFLI performs well on this test. Out of the six time steps, only two raise a
difficulty, and even at these two time steps, P-LFLI is much more accurate
than FI for a comparable CPU time (see Table~\ref{tab:t4}): with
$\Delta t=10^{-3}$, P-LFLI reaches the error $1.31\cdot10^{-3}$ in $150$~s,
whereas FI with $\Delta t=0.01$ reaches $2.90\cdot10^{-2}$ in $134$~s, and
with $\Delta t=5\cdot10^{-4}$, P-LFLI reaches $2.88\cdot10^{-4}$ in $296$~s,
whereas FI with $\Delta t=0.005$ reaches $7.91\cdot10^{-3}$ in $197$~s. However, P-LFLI has been designed to approach the accuracy of FI, not to surpass it at some time steps and to be outperformed by it at others. Like any method, P-LFLI calls for
improvements, and this test will be treated in a forthcoming paper, in
which an LFL strategy intended to remove this irregularity will be presented.

\begin{table}[pos=!ht]
\centering
\caption{Test 4: relative $L^2$ error at final time, CPU time and number of linear systems solved (Systems), of size $10\,000$ / $20\,000$.}
\label{tab:t4}
\footnotesize\setlength{\tabcolsep}{3pt}
\begin{tabular}{ccccccccccccc}
\hline
 & \multicolumn{3}{c}{SI} & \multicolumn{3}{c}{EXT} & \multicolumn{3}{c}{FI} & \multicolumn{3}{c}{P-LFLI} \\ \cmidrule(lr){2-4}\cmidrule(lr){5-7}\cmidrule(lr){8-10}\cmidrule(lr){11-13}
$\Delta t$ & Error & CPU (s) & Systems & Error & CPU (s) & Systems & Error & CPU (s) & Systems & Error & CPU (s) & Systems \\
\hline
0.05 & $9.39\mathrm{e}{-1}$ & 3 & 120/0 & $5.94\mathrm{e}{-1}$ & 3 & 120/0 & $6.63\mathrm{e}{-1}$ & 33 & 0/197 & $7.05\mathrm{e}{-1}$ & 8 & 102/31 \\
0.01 & $4.66\mathrm{e}{-1}$ & 15 & 600/0 & $6.58\mathrm{e}{-2}$ & 15 & 600/0 & $2.90\mathrm{e}{-2}$ & 134 & 0/801 & $1.91\mathrm{e}{-2}$ & 17 & 590/10 \\
0.005 & $2.87\mathrm{e}{-1}$ & 29 & 1200/0 & $2.54\mathrm{e}{-2}$ & 29 & 1200/0 & $7.91\mathrm{e}{-3}$ & 197 & 0/1200 & $7.29\mathrm{e}{-3}$ & 32 & 1184/18 \\
0.001 & $6.37\mathrm{e}{-2}$ & 146 & 6000/0 & $1.98\mathrm{e}{-3}$ & 147 & 6000/0 & $4.15\mathrm{e}{-4}$ & 1000 & 0/6000 & $1.31\mathrm{e}{-3}$ & 150 & 5990/10 \\
0.0005 & $3.19\mathrm{e}{-2}$ & 292 & 12000/0 & $5.77\mathrm{e}{-4}$ & 288 & 12000/0 & $1.17\mathrm{e}{-4}$ & 1992 & 0/12000 & $2.88\mathrm{e}{-4}$ & 296 & 11990/10 \\
0.0001 & $6.35\mathrm{e}{-3}$ & 1459 & 60000/0 & $2.67\mathrm{e}{-5}$ & 1439 & 60000/0 & $5.67\mathrm{e}{-6}$ & 9731 & 0/57024 & $3.40\mathrm{e}{-6}$ & 1465 & 59990/10 \\
\hline
\end{tabular}
\end{table}

\begin{table}[pos=!ht]
\centering
\caption{Test 4: P-LFLI, outcomes of the competition and of the acceptance test.}
\label{tab:t4lfl}
\small
\begin{tabular}{cccc}
\hline
$\Delta t$ & Fitted pair (\%) & EXT (\%) & Accept. / refresh. / reject. \\
\hline
0.05 & 87.5 & 12.5 & 50 / 1 / 0 \\
0.01 & 98.0 & 2.0 & 295 / 0 / 0 \\
0.005 & 99.2 & 0.8 & 591 / 0 / 1 \\
0.001 & 99.8 & 0.2 & 2995 / 0 / 0 \\
0.0005 & 99.4 & 0.6 & 5995 / 0 / 0 \\
0.0001 & 80.4 & 19.6 & 29995 / 0 / 0 \\
\hline
\end{tabular}
\end{table}

\FloatBarrier

\paragraph{\textit{Test 5}}
This test concerns the model \eqref{eq:solid} with the data of
\cite{chertock2008}: $\alpha=40$, $d_u=0.5$, $\rho=1.5$, $\delta=2$,
$d_v=0.25$, $\mu=10$, $\sigma=100$, $\gamma=1$, $d_w=0.25$ and
$\kappa=0.005$. By symmetry, the computation is performed on the quarter
domain $\Omega=(0,30)^2$, with $150\times150$ squares of side $0.2$, so that
$\mathrm{card}(\mathcal{T})=22\,500$. The initial data are a colony at the
corner of the domain, in a medium rich in nutrient,
\[
u_0(x)=\begin{cases}5\cos^2(\pi|x|/4) & \text{if } |x|\le2,\\ 0 & \text{otherwise,}\end{cases}
\qquad v_0=0,\qquad w_0=1 .
\]

The flux of $u$ is the flux \eqref{eq:ilin} with the P\'eclet number
\eqref{eq:pe4}. Writing $g(s)=\delta s^2/(1+s^2)$, $r(s)=s/(1+s^2)$ and
$G(s)=\mu s^2/(\sigma+s^2)$, the linearized step reads
\begin{align}
&m(K)\,\frac{3w^{n+1}_K - 4w^n_K + w^{n-1}_K}{2\Delta t}
 - d_w\sum_{\sigma\in\mathcal{E}_K}\tau_\sigma\,\mathrm{D}w^{n+1}_{K,\sigma}
 + \kappa\,m(K)\,\tilde u^{n+1}_K\,r\bigl(\tilde w^{n+1}_K\bigr)\,w^{n+1}_K = 0,
\label{eq:l5w}\\[4pt]
&m(K)\,\frac{3v^{n+1}_K - 4v^n_K + v^{n-1}_K}{2\Delta t}
 - d_v\sum_{\sigma\in\mathcal{E}_K}\tau_\sigma\,\mathrm{D}v^{n+1}_{K,\sigma}
 + \gamma\,m(K)\,\tilde u^{n+1}_K\,v^{n+1}_K
 = m(K)\,w^{n+1}_K\,G\bigl(\tilde u^{n+1}_K\bigr),
\label{eq:l5v}\\[4pt]
&m(K)\,\frac{3u^{n+1}_K - 4u^n_K + u^{n-1}_K}{2\Delta t}
 + \sum_{\sigma\in\mathcal{E}_K} F^{n+1}_{K,\sigma}
 + \rho\,m(K)\,\tilde u^{n+1}_K\,u^{n+1}_K
 = \rho\,m(K)\,\tilde u^{n+1}_K\,g\bigl(w^{n+1}_K\bigr).
\label{eq:l5u}
\end{align}
The three equations are solved in this order, each of them being linear in
its unknown, and their matrices are M-matrices. FI solves
\eqref{eq:l5w}--\eqref{eq:l5u} together, with $\tilde u^{n+1}$ and
$\tilde w^{n+1}$ replaced by $u^{n+1}$ and $w^{n+1}$, that is, a system of
size $67\,500$ at each Newton iteration, whereas the linearized schemes solve
three systems of size $22\,500$ per step. Contrary to the previous tests, two
quantities must be predicted, $u$ and $w$. SI takes $u^n$ and $w^n$, and EXT
the extrapolations $2u^n-u^{n-1}$ and $2w^n-w^{n-1}$. In P-LFLI, each of the
two fields has its own locally fitted predictor, its own ratio $S$ and its
own threshold $\beta$: a step is rejected if one of the two ratios exceeds
$1/2$, it is refreshed if one of them exceeds its own threshold $1/\beta$,
and it is accepted otherwise, each threshold being then updated by its own
ratchet \eqref{eq:ratchet}.

\begin{figure}[pos=!ht]
\centering
\includegraphics[width=0.75\textwidth]{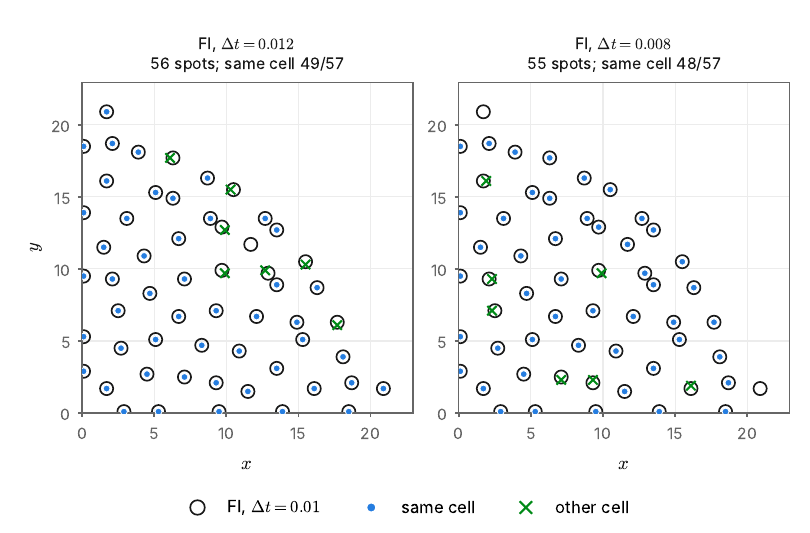}
\caption{Test 5: spots computed at $T=24$ by FI with $\Delta t=0.012$ and $\Delta t=0.008$ (filled marks), superposed on the spots computed by FI with $\Delta t=0.01$ (open circles).}
\label{fig:t5fi}
\end{figure}

The colony expands as a front which leaves behind it a ring, and the ring
breaks into isolated spikes, which form new rings of spots as the front
progresses. These spiky patterns make the problem very challenging
numerically, because they are very sensitive to small perturbations. For
this model, whose patterns change their structure for a small variation of
the time step, a pointwise error with respect to a reference solution loses
its meaning at large times. To the best of our knowledge, no quantitative
comparison of time discretizations has been reported for it. This
sensitivity is illustrated in Fig.~\ref{fig:t5fi}, where the spots computed
at $T=24$ by FI with $\Delta t=0.012$ and $\Delta t=0.008$ are superposed on
those computed by FI with $\Delta t=0.01$. A spot is a local maximum of $u$
over the $5\times5$ control volumes around it, with $u>4$. With
$\Delta t=0.01$, FI produces $57$ spots, and a change of the time step by
only $20\%$ changes the pattern: FI produces $56$ spots with
$\Delta t=0.012$ and $55$ with $\Delta t=0.008$, of which $49$ and $48$ only
lie in the same control volume as a spot of FI with $\Delta t=0.01$, and the
relative $L^2$
difference between the cell densities exceeds $0.17$ in both cases.

The schemes are therefore compared with FI with $\Delta t=0.01$, all of them
with the same time step, through two criteria: the location of the spots,
measured by the number of spots lying in the same control volume as a spot
of FI, and the number of spots. To the best of our knowledge, it is the first
time that a criterion based on the superposition of the spots is used to
compare numerical schemes on such highly sensitive models.

\begin{figure}[pos=!ht]
\centering
\includegraphics[width=0.75\textwidth]{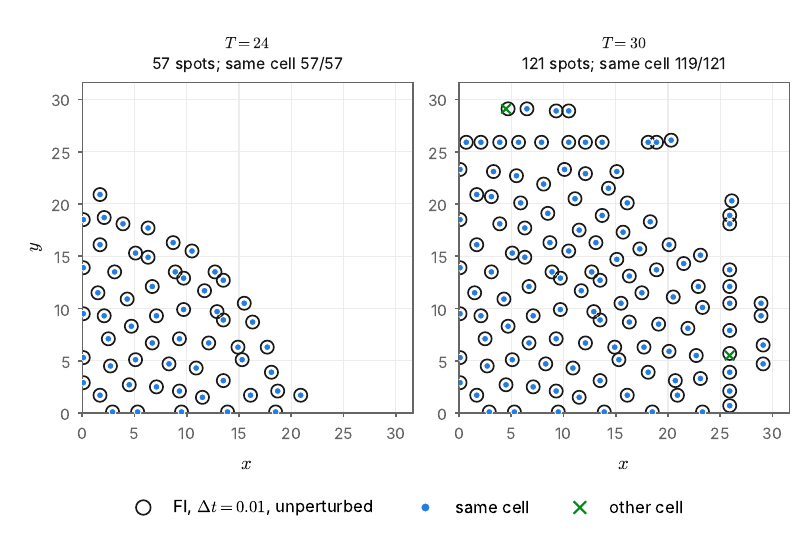}
\caption{Test 5: spots of FI with $\Delta t=0.01$ after a perturbation of $u$ of amplitude $10^{-12}$ at $T=18$ (filled marks), superposed on the spots of the unperturbed computation (open circles), at $T=24$ and $T=30$.}
\label{fig:t5pert}
\end{figure}

Before that, it must be checked that such a comparison makes sense, that is,
that the sensitivity of the model does not reach the level of the round-off
errors. To this end, the computation of FI with $\Delta t=0.01$ is
restarted at $T=18$ from the last two levels, once without any change and
once after a perturbation of $u$ by a random noise of amplitude $10^{-12}$,
the same on the two levels and truncated so as to keep $u\ge0$. The
unperturbed restart reproduces the original computation exactly. The two
patterns are compared at $T=24$ and $T=30$ in Fig.~\ref{fig:t5pert}. At
$T=24$, the relative $L^2$ difference on $u$ is only $3.4\cdot10^{-10}$, and
the $57$ spots lie in the same control volumes. At $T=30$, the difference
has grown to $0.12$; the two computations still produce $121$ spots, but
two of them are no longer in the same
control volume. These results do not allow the comparison to be carried out
up to $T=30$. At this time, FI itself may give a different structure on
another computer or in another programming language, and the error left by
the stopping criterion of Newton's method, even with a tolerance of
$10^{-10}$, is much larger than the perturbation considered here, so that its
effects may be much more serious. The comparison is thus restricted to
$T=18$ and $T=24$.

\begin{figure}[pos=!ht]
\centering
\includegraphics[width=\textwidth]{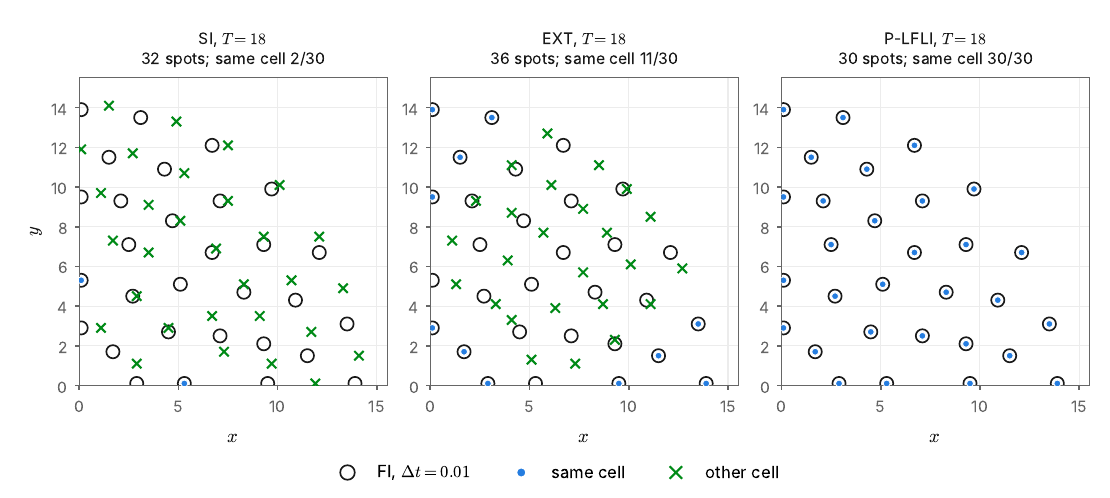}
\caption{Test 5: spots computed at $T=18$ with $\Delta t=0.01$ by SI, EXT and P-LFLI (filled marks), superposed on the spots computed by FI with $\Delta t=0.01$ (open circles).}
\label{fig:t5T18}
\end{figure}

\begin{figure}[pos=!ht]
\centering
\includegraphics[width=\textwidth]{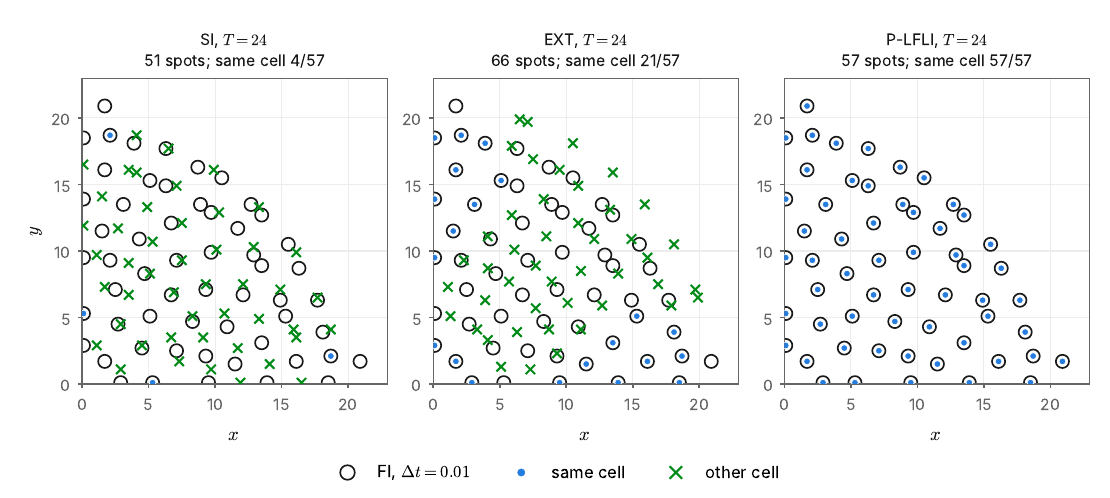}
\caption{Test 5: spots computed at $T=24$ with $\Delta t=0.01$ by SI, EXT and P-LFLI (filled marks), superposed on the spots computed by FI with $\Delta t=0.01$ (open circles).}
\label{fig:t5T24}
\end{figure}

The spots of SI, EXT and P-LFLI are superposed on those of FI in
Figs.~\ref{fig:t5T18} and~\ref{fig:t5T24}, and the results are gathered in
Table~\ref{tab:t5}. At $T=18$, FI produces $30$ spots. All the spots of
P-LFLI lie in the same control volumes as those of FI, the relative $L^2$
difference between the two cell densities being $1.6\cdot10^{-4}$, whereas
only $2$ of the $32$ spots of SI and $11$ of the $36$ spots of EXT lie in
the same control volume as a spot of FI. At $T=24$, P-LFLI still reproduces
the $57$ spots of FI in the same control volumes, whereas only $4$ of the
$51$ spots of SI and $21$ of the $66$ spots of EXT do so. P-LFLI thus
follows FI more closely than FI itself with $\Delta t=0.012$ or
$\Delta t=0.008$. The linearized schemes, on the contrary, lose the pattern:
SI produces a pattern of similar density but shifted, and EXT produces too
many spots. P-LFLI obtains these results for a CPU time $4.3$ to $4.5$
times smaller than that of FI, and only $1.5$ to $1.6$ times larger than
that of SI and EXT. P-LFLI calls Newton's method more often in this test
than in the previous ones: up to $T=24$, $181$ of the $2400$ steps, that is,
about $7.5\%$, are nonlinear steps, and P-LFLI solves $478$ systems of size
$67\,500$, that is, about $9.3\%$ of those of FI. This is expected, since this
problem is of another level of difficulty, and these percentages remain
modest in view of it. Over this interval, the acceptance test leads to $41$
refreshments and $3$ rejections, and the fitted pair wins $99.6\%$ of the
fits for $u$ and about $50\%$ for $w$, which varies little.

\begin{table}[pos=!ht]
\centering
\caption{Test 5: number of spots, percentage of the spots of FI with $\Delta t=0.01$ that have a spot of the scheme in the same control volume (Same cell), CPU time and number of linear systems solved (Systems), of size $22\,500$ / $67\,500$.}
\label{tab:t5}
\footnotesize\setlength{\tabcolsep}{4pt}
\begin{tabular}{lccccccccc}
\hline
 & & \multicolumn{4}{c}{$T=18$} & \multicolumn{4}{c}{$T=24$} \\ \cmidrule(lr){3-6}\cmidrule(lr){7-10}
Scheme & $\Delta t$ & Spots & Same cell & CPU (s) & Systems & Spots & Same cell & CPU (s) & Systems \\
\hline
FI & 0.012 & 30 & 96.7\% & 3578 & 0/3234 & 56 & 86.0\% & 4782 & 0/4372 \\
FI & 0.01 & 30 & -- & 4250 & 0/3817 & 57 & -- & 5648 & 0/5141 \\
FI & 0.008 & 30 & 83.3\% & 5341 & 0/4697 & 55 & 84.2\% & 7029 & 0/6302 \\
SI & 0.01 & 32 & 6.7\% & 610 & 5400/0 & 51 & 7.0\% & 816 & 7200/0 \\
EXT & 0.01 & 36 & 36.7\% & 612 & 5400/0 & 66 & 36.8\% & 816 & 7200/0 \\
P-LFLI & 0.01 & 30 & 100\% & 937 & 5067/306 & 57 & 100\% & 1303 & 6666/478 \\
\hline
\end{tabular}
\end{table}

This comparison is not a measure of accuracy, since FI with $\Delta t=0.01$
is not the exact solution. It shows, however, the remarkable ability of
P-LFLI to follow the behaviour of FI on a highly sensitive problem, where
the usual linearized schemes fail.

\FloatBarrier

\section{Conclusion}
\label{sec:conclusion}

Linearized implicit schemes owe their low cost to a single choice, the state
at which the nonlinear terms are evaluated, and their accuracy depends
entirely on it. The locally fitted linearization introduced in this paper
makes this choice local: each control volume follows its own prediction
rule, fitted on the latest levels of the solution, refreshed by a few
nonlinear steps when needed, and checked before being used. The
resulting method, P-LFLI, keeps the structure and the cost of a linearized
scheme, and the nonlinear steps it needs are few and called only when the
prediction degrades. On the chemotaxis models considered here, it has
reached, in most cases, an accuracy very close to that of the fully implicit
scheme, for a cost of the same order as that of the linearized schemes.

The present work is a first step. The test in a liquid medium (Section~\ref{sec:spots}) has shown that the
accuracy of P-LFLI may vary with the time step, and that the local predictor
can still be made more accurate; improving the local prediction will be the subject of
a forthcoming paper. Finally, nothing in the construction is specific to chemotaxis, and the
locally fitted linearization should apply to any coupled nonlinear system of
partial differential equations that a linearized implicit scheme can solve.
It must nevertheless be extended to other time discretizations and tested on
other models before it can be regarded as well established.

\section*{Declaration of competing interest}
The author declares that he has no known competing financial interests or
personal relationships that could have appeared to influence the work
reported in this paper.

\section*{Data availability}
The codes and data supporting the results of this paper will be deposited in
a public repository after a positive first round of review.

\section*{Declaration of generative AI and AI-assisted technologies in the manuscript preparation process}
During the preparation of this work, the author used Claude Opus 5.5
(Anthropic) in order to assist in the writing of the manuscript, for a
clearer communication of the author's ideas, to draw the explanatory
schematics of Figs.~\ref{fig:duel} and~\ref{fig:run} from ideas of the
author, and to assist in writing some Python codes of the numerical tests.
The novel contributions of this paper, namely the development of the P-LFLI
method and the design of Test 5, are exclusively the work of the author,
from the initial idea to the final conception.
After using this tool, the author reviewed and edited the content as needed
and takes full responsibility for the content of the published article.

\bibliographystyle{unsrtnat}
\bibliography{refs}

@article{budrene1991,
  author  = {E. O. Budrene and H. C. Berg},
  title   = {Complex patterns formed by motile cells of {\itshape {E}scherichia coli}},
  journal = {Nature},
  volume  = {349},
  year    = {1991},
  pages   = {630--633}
}

@article{budrene1995,
  author  = {E. O. Budrene and H. C. Berg},
  title   = {Dynamics of formation of symmetrical patterns by chemotactic bacteria},
  journal = {Nature},
  volume  = {376},
  year    = {1995},
  pages   = {49--53}
}

@article{murray1990,
  author  = {J. D. Murray and D. C. Deeming and M. W. J. Ferguson},
  title   = {Size-dependent pigmentation-pattern formation in embryos of
             {\itshape {A}lligator mississippiensis}: time of initiation of
             pattern generation mechanism},
  journal = {Proc. R. Soc. B},
  volume  = {239},
  year    = {1990},
  pages   = {279--293}
}

@article{keller1970,
  author  = {E. F. Keller and L. A. Segel},
  title   = {Initiation of slime mold aggregation viewed as an instability},
  journal = {J. Theor. Biol.},
  volume  = {26},
  year    = {1970},
  pages   = {399--415}
}

@article{painter2019,
  author  = {K. J. Painter},
  title   = {Mathematical models for chemotaxis and their applications in
             self-organisation phenomena},
  journal = {J. Theor. Biol.},
  volume  = {481},
  year    = {2019},
  pages   = {162--182}
}

@article{hillen2009,
  author  = {T. Hillen and K. J. Painter},
  title   = {A user's guide to {PDE} models for chemotaxis},
  journal = {J. Math. Biol.},
  volume  = {58},
  year    = {2009},
  pages   = {183--217}
}

@article{horstmann2003,
  author  = {D. Horstmann},
  title   = {From 1970 until now: the {Keller--Segel} model in chemotaxis and
             its consequences {I}},
  journal = {Jahresber. Dtsch. Math. Ver.},
  volume  = {105},
  year    = {2003},
  pages   = {103--165}
}

@book{perthame2007,
  author    = {B. Perthame},
  title     = {Transport Equations in Biology},
  publisher = {Birkh\"auser},
  address   = {Basel},
  year      = {2007}
}

@article{mostajeran2023,
  author  = {F. Mostajeran and S. M. Hosseini},
  title   = {A novel growing wavelet neural network algorithm for solving
             chemotaxis systems with blow-up},
  journal = {Math. Methods Appl. Sci.},
  volume  = {46},
  number  = {15},
  year    = {2023},
  pages   = {16255--16281}
}

@article{shi2023,
  author  = {D. Shi and C. Li},
  title   = {A linearized decoupled {Crank--Nicolson} {FEM} for
             {Keller--Segel} chemotactic model with nonlinear secretion},
  journal = {Commun. Nonlinear Sci. Numer. Simul.},
  volume  = {118},
  year    = {2023}
}

@article{chen2026,
  author  = {C.-A. Chen and C. Liu and M. Zhong},
  title   = {Learning profile functions in {Keller--Segel} models},
  journal = {Adv. Comput. Sci. Eng.},
  volume  = {10},
  year    = {2026},
  pages   = {21--46}
}

@article{jungel2019,
  author  = {A. J\"ungel and O. Leingang},
  title   = {Blow-up of solutions to semi-discrete parabolic-elliptic
             {Keller--Segel} models},
  journal = {Discrete Contin. Dyn. Syst. Ser. B},
  volume  = {24},
  year    = {2019},
  pages   = {4755--4782}
}

@article{oster1989,
  author  = {G. F. Oster and J. D. Murray},
  title   = {Pattern formation models and developmental constraints},
  journal = {J. Expl. Zool.},
  volume  = {251},
  year    = {1989},
  pages   = {186--202}
}

@article{akhmouch2017cam,
  author  = {M. Akhmouch and M. {Benzakour Amine}},
  title   = {A corrected decoupled scheme for chemotaxis models},
  journal = {J. Comput. Appl. Math.},
  volume  = {323},
  year    = {2017},
  pages   = {36--52}
}

@article{benzakour2020,
  author  = {M. {Benzakour Amine}},
  title   = {Linearized implicit methods based on a single-layer neural
             network: application to {Keller--Segel} models},
  journal = {J. Sci. Comput.},
  volume  = {85},
  number  = {4},
  year    = {2020}
}

@article{aida2006,
  author  = {M. Aida and T. Tsujikawa and M. Efendiev and A. Yagi and M. Mimura},
  title   = {Lower estimate of the attractor dimension for a chemotaxis growth
             system},
  journal = {J. Lond. Math. Soc.},
  volume  = {74},
  number  = {2},
  year    = {2006},
  pages   = {453--474}
}

@article{winkler2010,
  author  = {M. Winkler},
  title   = {Boundedness in the higher-dimensional parabolic-parabolic
             chemotaxis system with logistic source},
  journal = {Commun. Partial Differ. Equ.},
  volume  = {35},
  year    = {2010},
  pages   = {1516--1537}
}

@article{strehl2010,
  author  = {R. Strehl and A. Sokolov and D. Kuzmin and S. Turek},
  title   = {A flux-corrected finite element method for chemotaxis problems},
  journal = {Comput. Methods Appl. Math.},
  volume  = {10},
  number  = {2},
  year    = {2010},
  pages   = {219--232}
}

@article{strehl2013,
  author  = {R. Strehl and A. Sokolov and D. Kuzmin and D. Horstmann and S. Turek},
  title   = {A positivity-preserving finite element method for chemotaxis
             problems in 3{D}},
  journal = {J. Comput. Appl. Math.},
  volume  = {239},
  year    = {2013},
  pages   = {290--303}
}

@article{akhmouch2016,
  author  = {M. Akhmouch and M. {Benzakour Amine}},
  title   = {Semi-implicit finite volume schemes for a chemotaxis-growth model},
  journal = {Indag. Math.},
  volume  = {27},
  number  = {3},
  year    = {2016},
  pages   = {702--720}
}

@article{akhmouch2017calcolo,
  author  = {M. Akhmouch and M. {Benzakour Amine}},
  title   = {A time semi-exponentially fitted scheme for chemotaxis-growth
             models},
  journal = {Calcolo},
  volume  = {54},
  number  = {2},
  year    = {2017},
  pages   = {609--641}
}

@article{zhao2020,
  author  = {S. Zhao and X. Xiao and J. Zhao and X. Feng},
  title   = {A {Petrov--Galerkin} finite element method for simulating
             chemotaxis models on stationary surfaces},
  journal = {Comput. Math. Appl.},
  volume  = {79},
  number  = {11},
  year    = {2020},
  pages   = {3189--3205}
}

@article{tyson1999prsb,
  author  = {R. Tyson and S. R. Lubkin and J. D. Murray},
  title   = {A minimal mechanism for bacterial pattern formation},
  journal = {Proc. R. Soc. Lond. B},
  volume  = {266},
  year    = {1999},
  pages   = {299--304}
}

@article{tyson1999jmb,
  author  = {R. Tyson and S. R. Lubkin and J. D. Murray},
  title   = {Model and analysis of chemotactic bacterial patterns in a liquid
             medium},
  journal = {J. Math. Biol.},
  volume  = {38},
  year    = {1999},
  pages   = {359--375}
}

@article{tyson2000,
  author  = {R. Tyson and L. G. Stern and R. J. LeVeque},
  title   = {Fractional step methods applied to a chemotaxis model},
  journal = {J. Math. Biol.},
  volume  = {41},
  year    = {2000},
  pages   = {455--475}
}

@article{chertock2008,
  author  = {A. Chertock and A. Kurganov},
  title   = {A second-order positivity preserving central-upwind scheme for
             chemotaxis and haptotaxis models},
  journal = {Numer. Math.},
  volume  = {111},
  year    = {2008},
  pages   = {169--205}
}

@article{chiu2007,
  author  = {C. Chiu and J.-L. Yu},
  title   = {An optimal adaptive time-stepping scheme for solving
             reaction-diffusion-chemotaxis systems},
  journal = {Math. Biosci. Eng.},
  volume  = {4},
  number  = {2},
  year    = {2007},
  pages   = {187--203}
}

@article{yang2014,
  author  = {X. Yang and B. Shi and Z. Chai},
  title   = {Coupled lattice {Boltzmann} method for generalized
             {Keller--Segel} chemotaxis model},
  journal = {Comput. Math. Appl.},
  volume  = {68},
  year    = {2014},
  pages   = {1653--1670}
}

@article{xiao2019,
  author  = {X. Xiao and X. Feng and Y. He},
  title   = {Numerical simulations for the chemotaxis models on surfaces via a
             novel characteristic finite element method},
  journal = {Comput. Math. Appl.},
  volume  = {78},
  number  = {1},
  year    = {2019},
  pages   = {20--34}
}

@article{strehl2012,
  author  = {R. Strehl and A. Sokolov and S. Turek},
  title   = {Efficient, accurate and flexible finite element solvers for
             chemotaxis problems},
  journal = {Comput. Math. Appl.},
  volume  = {64},
  number  = {3},
  year    = {2012},
  pages   = {175--189}
}

@article{zhou2017,
  author  = {G. Zhou and N. Saito},
  title   = {Finite volume methods for a {Keller--Segel} system: discrete
             energy, error estimates and numerical blow-up analysis},
  journal = {Numer. Math.},
  volume  = {135},
  number  = {1},
  year    = {2017},
  pages   = {265--311}
}

@article{andreianov2011,
  author  = {B. Andreianov and M. Bendahmane and M. Saad},
  title   = {Finite volume methods for degenerate chemotaxis model},
  journal = {J. Comput. Appl. Math.},
  volume  = {235},
  number  = {14},
  year    = {2011},
  pages   = {4015--4031}
}

@article{herda2025,
  author  = {M. Herda and A. Trescases and A. Zurek},
  title   = {A finite volume scheme for the local sensing chemotaxis model},
  journal = {SMAI J. Comput. Math.},
  volume  = {11},
  year    = {2025},
  pages   = {637--676}
}

@article{hu2026,
  author  = {H. Hu and J. Zeng and M. Wu and K. Pan},
  title   = {A superconvergent two-grid finite element method for the
             {Keller--Segel} equations with cross-diffusion and logistic
             source},
  journal = {J. Sci. Comput.},
  volume  = {109},
  number  = {2},
  year    = {2026}
}

@article{kim2011,
  author  = {J. Kim and H. A. Tchelepi and R. Juanes},
  title   = {Stability and convergence of sequential methods for coupled flow
             and geomechanics: drained and undrained splits},
  journal = {Comput. Methods Appl. Mech. Engrg.},
  volume  = {200},
  year    = {2011},
  pages   = {2094--2116}
}

@article{mikelic2013,
  author  = {A. Mikeli\'c and M. F. Wheeler},
  title   = {Convergence of iterative coupling for coupled flow and
             geomechanics},
  journal = {Comput. Geosci.},
  volume  = {17},
  number  = {3},
  year    = {2013},
  pages   = {455--461}
}

@article{moncorge2018,
  author  = {A. Moncorg\'e and H. A. Tchelepi and P. Jenny},
  title   = {Sequential fully implicit formulation for compositional
             simulation using natural variables},
  journal = {J. Comput. Phys.},
  volume  = {371},
  year    = {2018},
  pages   = {690--711}
}

@article{chamoun2014,
  author  = {G. Chamoun and M. Saad and R. Talhouk},
  title   = {Monotone combined edge finite volume-finite element scheme for
             anisotropic {Keller--Segel} model},
  journal = {Numer. Methods Partial Differ. Equ.},
  volume  = {30},
  number  = {3},
  year    = {2014},
  pages   = {1030--1065}
}

@incollection{eymard2000,
  author    = {R. Eymard and T. Gallou\"et and R. Herbin},
  title     = {Finite volume methods},
  booktitle = {Handbook of Numerical Analysis, Vol. {VII}},
  editor    = {P. G. Ciarlet and J. L. Lions},
  publisher = {North-Holland},
  address   = {Amsterdam},
  year      = {2000},
  pages     = {713--1020}
}

@article{ilin1969,
  author  = {A. M. Il'in},
  title   = {Differencing scheme for a differential equation with a small
             parameter affecting the highest derivative},
  journal = {Mat. Zametki},
  volume  = {6},
  year    = {1969},
  pages   = {237--248}
}

@article{scharfetter1969,
  author  = {D. L. Scharfetter and H. K. Gummel},
  title   = {Large signal analysis of a silicon read diode},
  journal = {IEEE Trans. Electron Devices},
  volume  = {16},
  year    = {1969},
  pages   = {64--77}
}

@article{lazarov1996,
  author  = {R. D. Lazarov and I. D. Mishev and P. S. Vassilevski},
  title   = {Finite volume methods for convection-diffusion problems},
  journal = {SIAM J. Numer. Anal.},
  volume  = {33},
  number  = {1},
  year    = {1996},
  pages   = {31--55}
}

@article{jungel2024,
  author  = {A. J\"ungel and M. Vetter},
  title   = {A convergent entropy-dissipating {BDF2} finite-volume scheme
             for a population cross-diffusion system},
  journal = {Comput. Methods Appl. Math.},
  volume  = {24},
  year    = {2024},
  pages   = {725--746}
}

@article{filbet2006,
  author  = {F. Filbet},
  title   = {A finite volume scheme for the {P}atlak--{K}eller--{S}egel
             chemotaxis model},
  journal = {Numer. Math.},
  volume  = {104},
  year    = {2006},
  pages   = {457--488}
}

@book{kelley2003,
  author    = {C. T. Kelley},
  title     = {Solving Nonlinear Equations with {N}ewton's Method},
  series    = {Fundamentals of Algorithms},
  volume    = {1},
  publisher = {SIAM},
  address   = {Philadelphia},
  year      = {2003}
}

@article{hai2009,
  author  = {D. D. Hai and A. Yagi},
  title   = {Numerical computations and pattern formation for chemotaxis-growth model},
  journal = {Sci. Math. Jpn.},
  note    = {Online e-2009},
  pages   = {437--443},
  year    = {2009}
}

@article{wang2022,
  author  = {S. Wang and S. Zhou and S. Shi and W. Chen},
  title   = {Fully decoupled and energy stable {BDF} schemes for a class of
             {Keller--Segel} equations},
  journal = {J. Comput. Phys.},
  volume  = {449},
  pages   = {110799},
  year    = {2022}
}

@article{xu2025,
  author  = {J. Xu and H. Fu},
  title   = {A decoupled linear, mass-conservative block-centered finite
             difference method for the {Keller--Segel} chemotaxis system},
  journal = {J. Comput. Phys.},
  volume  = {526},
  pages   = {113775},
  year    = {2025}
}

\end{document}